\documentclass[11pt, a4paper]{article}
\usepackage{amssymb,amsmath,amsthm}
\usepackage{fancyhdr}
\usepackage[british]{babel}
\usepackage{enumitem}
\usepackage{lineno}
\usepackage{authblk}
\usepackage{tikz}
\usepackage{todonotes}

\usepackage{hyperref}
\usepackage[margin=2.5cm]{geometry}

\newtheorem{theorem}{Theorem}[section]

\newtheorem{lemma}[theorem]{Lemma}
\newtheorem{cor}[theorem]{Corollary}

\theoremstyle{definition}

\newtheorem{fac}{Fact}

\newtheorem{defn}[theorem]{Definition}

\newcommand{\<}{\subseteq}

\title{Cycle-factors in randomly perturbed digraphs}

\author[]{Ming Chen\thanks{Corresponding author, Email: {\tt chenming314@jsnu.edu.cn}, Supported by National Key Research and Development Program of China (2024YFA1013900).}}
\author[]{Yong Lu\thanks{Email: {\tt luyong@jsnu.edu.cn}, Supported by National Nature Science Foundations of China (12371348).}}
\author[]{Zhengke Miao\thanks{Email: {\tt zkmiao@jsnu.edu.cn}, Supported by National Nature Science Foundations of China (12431013).}}
\author[]{Yuxuan Wang\thanks{Email: {\tt 2020241322@jsnu.edu.cn}.}}
\author[]{Shan Zhou\thanks{Email: {\tt zhous@jsnu.edu.cn}.}}
\affil[]{School of Mathematics and Statistics, Jiangsu Normal University, Xuzhou, China.}
\begin{document}
\maketitle

\begin{abstract}
Recently, B\"{o}ttcher, Parczyk, Sgueglia, and Skokan studied the factorization problem for cycles in randomly perturbed graphs $G\cup G(n, c/n)$.
Their result can be seen as an interpolation between the Johansson-Kahn-Vu Theorem for $C_{\ell}$-factors and the resolution of the El-Zahar Conjecture for $C_{\ell}$-factors by Abbasi.

In this work, we obtain an analogue of their result in randomly perturbed digraphs.
Given $\mu>0$ and $\ell\geq 3$, there exists $c>0$ such that the following holds for sufficiently large $n\in \ell\mathbb{N}$.
Let $D_0$ be an $n$-vertex digraph with $\delta^{0}(D_0)\geq (1/\ell+\mu)n$, and $\overline{C_{\ell}}$ be any oriented cycle on $\ell$ vertices.
Then $D_0\cup D(n, c/n)$ a.a.s. contains a $\overline{C_{\ell}}$-factor.
For every fixed $\frac{1}{\ell}<\alpha<\frac{1}{\ell}\lceil\frac{\ell}{2}\rceil$, we show that a linear number of random directed edges is necessary in general when $\delta^0(D_0)\geq\alpha n$.
In the proof, we use a directed edge together with a bidirected path to embed an oriented cycle in the clusters of a star.
\end{abstract}

\section{Introduction}\label{sec1}

Let $H$ be an $h$-vertex graph and $G$ be an $n$-vertex graph.
An $H$-\emph{tiling} in $G$ is a collection of vertex-disjoint subgraphs of $G$ isomorphic to $H$.
An $H$-\emph{factor} is an $H$-tiling which covers all the vertices of $G$.
The random graph model we consider here is the \emph{binomial random graph} $G(n, p)$, which denotes the probability space whose points are graphs with vertex set $[n]=\{1, 2, \dots, n\}$ where each pair of vertices forms an edge randomly and independently with probability $p$.
Given a graph property $\mathcal{P}$, we say that $G(n, p)$ possesses $\mathcal{P}$ \emph{asymptotically almost surely}, or a.a.s. for brevity, if the probability that $G(n, p)$ possesses $\mathcal{P}$ tends to 1 as $n$ tends to infinity.
Determining sufficient conditions for the existence of an $H$-factor constitutes a central line of inquiry in extremal graph theory.
This is motivated in part by a result of Hell and Kirkpatrick \cite{1983Hell}, which established that the decision problem for $H$-factors is \emph{NP}-complete whenever every connected component of $H$ has at least three vertices.

We first summarize some known results in these two distinct settings, before turning to a well-studied hybrid of the two: the randomly perturbed (di)graph model.
The problem of determining the threshold for the existence of a perfect $H$-tiling in $G(n, p)$ attracted the attention of Erd\H{o}s in the early 1990s \cite{MR3524748}.
Erd\H{o}s particularly focused on the case when $H=K_3$ stating that `the correct answer will be probably about $n^{\frac{4}{3}}$ edges'.
There are many partial results toward this problem [see, e.g., \cite{MR1995686, MR1464569}].
Finally, in 2008, a celebrated work by Johansson, Kahn, and Vu \cite{MR2428975} not only resolved the problem for perfect $K_3$-tilings, but the general problem for perfect $H$-tilings for all so-called \emph{strictly balanced} graphs $H$.
When $H=C_{\ell}$ with $\ell\geq 3$, their result implies that the threshold for a $C_{\ell}$-factor in $G(n,p)$ is of order $n^{-(\ell-1)/\ell}(\log n)^{1/\ell}$ for $n\in\ell\mathbb{N}$.

Turning to minimum degree conditions that guarantee the existence of $C_{\ell}$-factors, we now review some key results in this direction.
Given $0\leq \alpha\leq 1$, let $G_{\alpha}$ be any $n$-vertex graph whose minimum degree is at least $\alpha n$.
Here and in the following, when we consider an $H$-factor, we assume that $h$ divides $n$.
The Dirac's theorem \cite{Dirac1952} says that $\alpha\geq \frac{1}{2}$ suffices for the existence of a perfect matching, which is a $C_2$-factor in degenerate sense.
The $C_{3}$-factor case was proved by Corr\'{a}di and Hajnal \cite{MR200185}.
They proved that $\alpha\geq \frac{2}{3}$ suffices for guaranteeing a $C_3$-factor.
Later, Abbasi \cite{abbasi}, generalised this, and confirmed a conjecture of El-Zahar by showing that any sufficiently large $n$-vertex graph $G$ with $\delta(G)\geq \frac{n}{\ell}\times \lceil\frac{\ell}{2}\rceil$ contains a $C_{\ell}$-factor.
Obviously, the even case and the odd case behave differently.
This is unsurprising, since the optimal minimum degree condition that forces an $H$-factor generally depends on the chromatic number or a related parameter, say the critical chromatic number.
For more results about $H$-factor and its generalizations, we refer the reader to the recent works in
\cite{MR3826512, MR2588541, DKDO2009, MR3406450, MR3526407}.

In both undirected and directed settings, Bohman, Frieze, and Martin \cite{MR1943857} combined these two settings, and introduced the randomly perturbed (di)graphs, which begins with a dense (di)graph and subsequently incorporates $m$ random edges.
The overarching question now is how many random edges are required to ensure that the resulting (di)graph \emph{asymptotically almost surely} (\emph{a.a.s.}) satisfies a given property, that is, with probability tending to 1 as the number of vertices $n$ tends to infinity.
For instance, Bohman, Frieze, and Martin \cite{MR1943857} proved that for any $\alpha>0$, there is a constant $c=c(\alpha)$ such that if we start with an arbitrary $n$-vertex graph $G$ of minimum degree $\delta(G)\geq \alpha n$ and add $cn$ random edges to it, then a.a.s. the resulting graph contains an Hamilton cycle.
When $\alpha\geq \frac{1}{2}$, the Dirac's theorem \cite{Dirac1952} implies that we do not need to add any random edges.
In the case $0<\alpha<\frac{1}{2}$, linear number of random edges are necessary by considering a complete bipartite graph with vertices classes of size $\alpha n$ and $(1-\alpha)n$.

There has also been interest in $H$-tilings in randomly perturbed graphs.
For instance, Balogh, Treglown, and Wagner \cite{MR3922775} studied the problem of perfect $H$-tilings in randomly perturbed graphs. Here, we only state their result in the case of $K_r$-tiling.

\begin{theorem}[Balogh, Treglown, and Wagner \cite{MR3922775}]\label{btw}
Let $r\geq 2$ and let $\alpha>0$. There is a constant $c=c(\alpha, r)>0$ such that if $p\geq cn^{-2/r}$ and $(G_n)_{n\in r\mathbb{N}}$ is a sequence of graphs with $|V(G_n)|=n$ and $\delta(G_n)\geq \alpha n$ then a.a.s. $G_n\cup G(n, p)$ contains a $K_r$-factor.
\end{theorem}

For more results about clique factors in randomly perturbed graphs, we refer the reader to the recent works in \cite{ MR4523858, MR4234994}.
Recently, B\"{o}ttcher, Parczyk, Sgueglia, and Skokan \cite{bpss1} also studied the problem of finding vertex-disjoint copies of cycles in randomly perturbed graphs.
Their result reads as follows.

\begin{theorem}[B\"{o}ttcher, Parczyk, Sgueglia, and Skokan, \cite{bpss1}]\label{bpss}
For any $\ell\geq 3$, and $\alpha\geq \frac{1}{\ell}$, there exists $c>0$ such that for any $n$-vertex graph $G$ with $\delta(G)\geq \alpha n$, the randomly perturbed graph $G\cup G(n, p)$ a.a.s. contains a $C_{\ell}$-factor
\begin{itemize}
  \item if $\alpha>\frac{1}{\ell}$ and $p\geq \frac{c}{n}$, and also
  \item if $\alpha=\frac{1}{\ell}$ and $p\geq \frac{c\log n}{n}$.
\end{itemize}
\end{theorem}

Theorem \ref{bpss} can be seen as an interpolation between the Johansson-Kahn-Vu Theorem \cite{MR2428975} for $C_{\ell}$-factor and the resolution of the El-Zahar Conjecture for $C_{\ell}$-factor by Abbasi \cite{abbasi}.

In this paper, we studied the factorization problem for oriented cycles in randomly perturbed digraph.
Note that the \emph{binomial random digraph} $D(n, p)$ is the digraph with vertex set $[n]$, where each of the $n(n-1)$ possible directed edges is present with probability $p$, independently of all other edges.
A seminal contribution to the theory of random digraph was made by Montgomery \cite{MR4808679} who established the sharp threshold for the appearance of any fixed orientation of a Hamilton cycle $H$ in $D(n, p)$, thereby answering a conjecture of Ferber and Long \cite{MR3938776} in a strong form. Depending on the orientation of $H$, the threshold here can vary from $p=(\log n)/(2n)$ to $p=\log n/n$.
There are also many results about spanning subgraphs in digraphs.
Ghouila-Houri \cite{MR0114771} proved that every strongly connected $n$-vertex digraph $D$ with minimum total degree $n$ contains a consistently oriented Hamilton cycle.
DeBiasio, K\"{u}hn, Molla, Osthus, and Taylor \cite{MR3390145} proved that $\delta^{0}(D)\geq \frac{n}{2}$ forces, for sufficiently large $n$, all possible orientations of a Hamilton cycle, except possibly the anti-directed Hamilton cycle.
DeBiasio and Molla \cite{MR3441654} proved that minimum semi-degree $\frac{n}{2}+1$ suffices for the anti-directed Hamilton cycle for sufficiently large even $n$.
In \cite{MR3371502}, Czygrinow, DeBiasio, Kierstead, and Molla also extended the Hajnal--Szemer\'{e}di theorem to digraphs.
For more results, we refer the reader to the recent results in \cite{MR3826512, MR3406450}.

Numerous results have also been established concerning spanning subgraphs in the context of randomly perturbed digraphs.
In \cite{MR1943857}, Bohman, Frieze, and Martin obtained an analogue of the Dirac's theorem in randomly perturbed digraphs.
\begin{theorem}[Bohman, Frieze, and Martin \cite{MR1943857}]
For every $\alpha>0$, there is a constant $c=c(\alpha)$ such that if $D_0$ is an $n$-vertex digraph with $\delta^{0}(D_0)\geq \alpha n$, then $D_0\cup D(n, c/n)$ a.a.s. contains a directed Hamilton cycle.
\end{theorem}

In the same setting, Krivelevich, Kwan, and Sudakov \cite{MR3568952} are able to show that $D_0\cup D(n, c/n)$ a.a.s. contains a directed cycle of every length between $2$ and $n$.
Recently, Araujo, Balogh, Krueger, Piga, and Treglown \cite{MR4700637} generalized the aforementioned two results in the same setting, and proved that $D_0\cup D(n, c/n)$ a.a.s. contains every orientation of a cycle of every length between $3$ and $n$.

Let $\overline{C_{\ell}}$ be any oriented cycle on $\ell$ vertices.
We use $\overrightarrow{C_{\ell}}$ to denote the cyclic cycle on $\ell$ vertices, i.e. the oriented cycle in which every vertex has out-degree one.
Now, we are ready to state our main result.

\begin{theorem}\label{thm11}
Given $\mu>0$ and $\ell\geq 3$, there exists $c>0$ such that the following holds for sufficiently large $n\in\ell\mathbb{N}$. Let $D_0$ be an $n$-vertex digraph with $\delta^{0}(D_0)\geq (\frac{1}{\ell}+\mu)n$.
Then $D_0\cup D(n, c/n)$ a.a.s. contains a $\overline{C_{\ell}}$-factor for every orientation $\overline{C_{\ell}}$ of $C_{\ell}$.
\end{theorem}

Here the factors for different orientations may use different partitions of the vertex set.
In the following, we fix an arbitrary orientation $\overline{C_{\ell}}$ of $C_{\ell}$.

For every fixed $\alpha\in(\frac{1}{\ell},\frac{1}{\ell}\lceil\frac{\ell}{2}\rceil)$, Theorem \ref{thm11} is asymptotically tight in the sense that one really needs to add a linear number of random directed edges to some $D_0$ with $\delta^0(D_0)=\lceil\alpha n\rceil$.
Indeed, following the construction in \cite{bpss1}, let $D_0$ be an $n$-vertex complete bipartite digraph with part sizes $\lceil\alpha n\rceil$ and $n-\lceil\alpha n\rceil$, say $A$ and $B$ respectively, with both directed edges between any two vertices in different parts.
We further add both directed edges between any two vertices in $A$.
It has minimum semi-degree $\lceil\alpha n\rceil$.
Suppose that a copy of $\overline{C_{\ell}}$ contains $s$ vertices in $B$ and $t$ directed edges with both ends in $B$.
By deleting from the $s$ vertices in $B$ one end of each of these $t$ directed edges, we obtain an independent set in $C_{\ell}$ of size at least $s-t$.
Thus, $s-t\leq\lfloor\frac{\ell}{2}\rfloor$.
Summing over the $\frac{n}{\ell}$ vertex-disjoint copies of $\overline{C_{\ell}}$, we need to add at least
\begin{center}
$|B|-\lfloor\frac{\ell}{2}\rfloor\frac{n}{\ell}
=\lceil\frac{\ell}{2}\rceil\frac{n}{\ell}-\lceil\alpha n\rceil$
\end{center}
random directed edges in $B$.

When $\ell$ is odd, the above interval is $(\frac{1}{\ell},\frac{\ell+1}{2\ell})$.
For any fixed $\alpha>\frac{\ell+1}{2\ell}$, Theorem 1.5 in \cite{MT26} by Molla and Treglown implies that we do not need to add any random directed edges.
When $\ell$ is even, the above interval is $(\frac{1}{\ell},\frac{1}{2})$.
By Theorem 1.7 in \cite{MT26}, $\alpha>\frac{\ell+1}{2\ell}$ suffices in general, leaving a gap between $\frac{1}{2}$ and $\frac{\ell+1}{2\ell}$.
For those orientations with the same number of forward and backward edges around the cycle, $\alpha>\frac{1}{2}$ already suffices by Corollary 1.3 in \cite{MT26}.

Next, we consider the case $0<\alpha<\frac{1}{\ell}$.
Let $D_0$, $A$ and $B$ be given as above (see also \cite{MR3922775, bpss1}).
Since at most $|A|$ vertex-disjoint copies of $\overline{C_{\ell}}$ intersect $A$, there are at least $\frac{n}{\ell}-\lceil\alpha n\rceil$ copies of $\overline{C_{\ell}}$ in $B$ in any $\overline{C_{\ell}}$-factor.
However, if $p=o(n^{-(\ell-1)/\ell})$, the expected number of copies of $\overline{C_{\ell}}$ in $D(n,p)[B]$ is at most $n^{\ell}p^{\ell}=o(n)$.
Thus, by Markov's inequality, $D_0\cup D(n,p)$ a.a.s. contains no $\overline{C_{\ell}}$-factor.
In particular, $p=c/n$ does not suffice for any constant $c>0$.
We give the corresponding upper bound in Section \ref{sec:small}.

Here, we want to point out a difficulty in considering the cyclic cycle.
For a non-cyclic oriented cycle, we can use two out-neighbors or two in-neighbors of a vertex in the center cluster of a star (see Lemma \ref{lem2.9}).
Even if all the directed edges from the center cluster to a leaf cluster are present, there may be no directed edge from the leaf cluster to the center cluster.
Moreover, a bidirected path in $N^{-}(u)\cap N^{+}(v)$ allows us to use $u$ as a sink-vertex and $v$ as a source-vertex, respectively (see Lemma \ref{lem2.21}).
Neither argument applies directly to $\overrightarrow{C_{\ell}}$, since every vertex of $\overrightarrow{C_{\ell}}$ has in-degree and out-degree one.
We shall show how to deal with both cases under the same minimum semi-degree condition.

\subsection{Proof strategy}
Our proof makes use of the absorption method and the Diregularity lemma.
The absorption method was introduced by R\"{o}dl, Ruci\'{n}ski, and Szemer\'{e}di in \cite{MR2500161}.
Since then, it has turned out to be an important tool for studying the existence of spanning structures in graphs, digraphs and hypergraphs.

The crux of our proof lies in how to access the randomness.
As is often the case with random (di)graph arguments, we only access the randomness through the following pseudorandom properties.
We first introduce some random digraph ingredients.

Recall that $D(n, p)$ is the digraph with vertex set $[n]$ where each of the $n(n-1)$ possible directed edges is present with probability $p$, independently of all other edges;
$D^{*}(n, p)$ is the digraph with vertex set $[n]$ where each possible pair of edges $uv$ and $vu$ are included together, independently of other edges, with probability $p$.

We also need the following result, observed by Montgomery \cite{MR4808679}, as a consequence of McDiarmid's coupling argument \cite{MR0688011}.
Note that an oriented graph is a digraph in which there is at most one directed edge between any pair of vertices.

\begin{lemma}[\cite{MR4808679}]\label{mon}
Let $p\in [0, 1]$ and $n\in \mathbb{N}$.
Let $\mathcal{H}$ be a set of oriented graphs with vertex set $[n]$ and let $D_0$ be a digraph with vertex set $[n]$.
Then
\begin{center}
$\mathbb{P}(\exists H\in \mathcal{H}: H\subset D_0\cup D(n, p))\geq \mathbb{P}(\exists H\in \mathcal{H}: H\subset D_0\cup D^{*}(n, p))$.
\end{center}
\end{lemma}

This lemma roughly reduces the problem to finding a $\overline{C_{\ell}}$-factor in $D_0\cup D^{*}(n, p)$.
For our purpose, $\mathcal{H}$ will consist of all $\overline{C_{\ell}}$-factors for the given orientation.
If $D_0\cup D^{*}(n, p)$ a.a.s. contains a $\overline{C_{\ell}}$-factor, then by Lemma \ref{mon}, $D_0\cup D(n, p)$ a.a.s. contains a $\overline{C_{\ell}}$-factor.
As there are at most $2^\ell$ orientations of $C_\ell$, we can apply Lemma \ref{mon} to each orientation separately and then use the union bound.
The similar idea also appears in \cite{MR4700637, MR4111715}.

As aforementioned, we need the following notation to access the random perturbation.
\begin{defn}[Pseudorandom]\label{def1}
For $1\leq t\leq n/2$, an $n$-vertex digraph $D$ is $t$-pseudorandom if for every vertex-disjoint $U, W\subseteq V(D)$ with $|U|=|W|=t$, there exists an edge $\overrightarrow{uv}$ directed from $U$ to $W$.
Moreover, if for every such $U,W$ there exist $u\in U$ and $v\in W$ such that $D$ contains both $uv$ and $vu$, then we call it $t$-bipseudorandom.
\end{defn}
For simplicity, we write $\varepsilon n$ for $\lceil\varepsilon n\rceil$ in the definition of bipseudorandomness.

%
The result of Araujo, Balogh, Krueger, Piga, and Treglown \cite{MR4700637} states that $D^{*}(n, c/n)$ a.a.s. expands well.

\begin{lemma}[\cite{MR4700637}]\label{lem1}
Let $0<\varepsilon<1/2$ and $c\geq \frac{4}{\varepsilon}\log\frac{e}{\varepsilon}$.
Then, with probability at least $1-\exp(-c\varepsilon^{2}n/2)$, the random digraph $D^{*}(n, c/n)$ is $\varepsilon n$-bipseudorandom.
\end{lemma}

In order to deal with all the orientations of $C_{\ell}$, we shall also use the following property of $D$.
\begin{itemize}
\item[$(*)$] For any $U_1,\dots,U_{\ell}\subseteq V(D)$ with $|U_i|\geq\varepsilon n$ for each $i\in[\ell]$ and $e_D(U_{\ell},U_1)\geq\varepsilon n^2$, there exists a bidirected path $(v_1,\dots,v_{\ell})$ in $D$ with $v_i\in U_i$ for each $i\in[\ell]$ and $v_{\ell}v_1\in E(D)$.
\end{itemize}
Here the sets $U_1,\dots,U_{\ell}$ are not necessarily disjoint, while the vertices $v_1,\dots,v_{\ell}$ are distinct.
Label the vertices of $\overline{C_{\ell}}$ in order around the cycle so that the edge between $\ell$ and $1$ is directed from $\ell$ to $1$.
Then $v_{\ell}v_1$ together with the bidirected path $(v_1,\dots,v_{\ell})$ gives a copy of $\overline{C_{\ell}}$, since we can choose either direction of each edge of the path.
In particular, if $\overline{C_{\ell}}=\overrightarrow{C_{\ell}}$, we simply take $v_1v_2,\dots,v_{\ell-1}v_\ell$.
Note that we do not prescribe the two end-vertices of the directed edge $v_\ell v_1$.
Indeed, for two given end-vertices, the expected number of bidirected paths on $\ell$ vertices joining them in $D^*(n,c/n)$ is at most $n^{\ell-2}(c/n)^{\ell-1}=O(1/n)$.
We shall show in Lemma \ref{lem:extra} that $D_0\cup D^{*}(n,c/n)$ a.a.s. satisfies $(*)$ for sufficiently large $c$.

Lemmas \ref{mon}, \ref{lem1} and \ref{lem:extra} imply that to prove Theorem \ref{thm11}, it suffices to prove the following result.

\begin{theorem}\label{thm3}
Given $\mu>0$ and $\ell\geq 3$, there exists $\varepsilon>0$ such that the following holds for sufficiently large $n\in\ell\mathbb{N}$.
Let $D$ be an $n$-vertex $\varepsilon n$-bipseudorandom digraph with
$\delta^{0}(D)\geq (\frac{1}{\ell}+\mu)n$.
If $\ell=3$ or $\overline{C_{\ell}}$ is cyclic, suppose further that $D$ satisfies $(*)$.
Then $D$ contains a $\overline{C_{\ell}}$-factor.
\end{theorem}

Note that for a non-cyclic oriented cycle on at least four vertices, we do not need $(*)$ in Theorem \ref{thm3}.
We also remark that, given $U\subseteq V(D)$ with $n'=|U|>0$, if $D$ satisfies $(*)$, then $D[U]$ satisfies $(*)$ with $\varepsilon(n/n')^2$ in place of $\varepsilon$.
Indeed, $\varepsilon(n/n')^2n'\geq\varepsilon n$ and $\varepsilon(n/n')^2(n')^2=\varepsilon n^2$.
The same choice of parameter also suffices for bipseudorandomness whenever $\lceil\varepsilon n^2/n'\rceil\leq n'/2$.

Now we sketch the proof idea of Theorem \ref{thm3}.
The main tasks are to (i) build an absorbing set, and (ii) cover almost all of the remaining vertices with a $\overline{C_{\ell}}$-tiling.

For (i), we need the following notation of absorbers and absorbing sets in \cite{MR4080942}.
\begin{defn}
  Let $G$ be an $n$-vertex graph and $H$ be an $h$-vertex graph. Then
\begin{itemize}
  \item[(1)] a subset $A\subseteq V(G)$ is a $\xi$-\emph{absorbing set} in $G$ for some constant $\xi$ if for any subset $U\subseteq V(G)\backslash A$ of size at most $\xi n$ and $|A\cup U|\in h\mathbb{N}$, $G[A\cup U]$ contains an $H$-factor.
  \item[(2)] for any subset $S\subseteq V(G)$ of size $h$ and an integer $t$, we call a subset $A_{S}\subseteq V(G)\backslash S$ an $(H, t)$-\emph{absorber} for $S$ if $|A_{S}|=ht$ and both $G[A_{S}]$ and $G[A_{S}\cup S]$ contain an $H$-factor.
\end{itemize}
\end{defn}
Widely used constructions of absorbing set by R\"{o}dl, Ruci\'{n}ski, and Szemer\'{e}di \cite{MR2500161} and H\`{a}n, Person, and Schacht \cite{MR2496914} rely on the property that
\begin{quote}
  \emph{every $h$-subset $S$ has $\Omega(n^{ht})$ $(H, t)$-absorbers for $S$.}
\end{quote}
However, in our setting this is usually impossible because when we construct the absorbers using the given minimum semi-degree and some random directed edges, it does not give such a strong counting.
Instead, a new approach due to Nenadov and Pehova \cite{MR4080942} guarantees an absorbing set provided that
\begin{quote}
\emph{every $h$-set $S$ has $\Omega(n)$ vertex-disjoint $(H, t)$-absorbers for $S$.}
\end{quote}

Our second task is to establish an almost perfect $\overline{C_{\ell}}$-tiling.
Before introducing the proof sketch of the almost covering part, we need the following important fact for non-cyclic oriented cycles.
We say a vertex in an oriented cycle is a \emph{source-vertex} (and \emph{sink-vertex}) if its out-degree (resp. in-degree) is two .

\begin{fac}\label{fac99}
Every non-cyclic oriented cycle contains at least one source-vertex, and the numbers of sink-vertex and source-vertex are equal.
\end{fac}

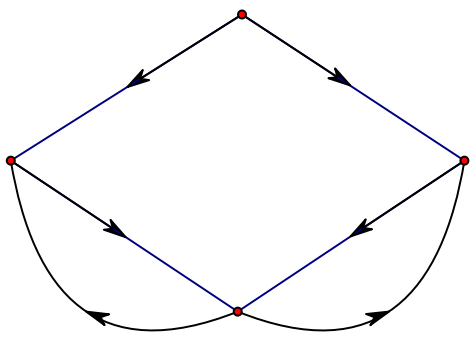
\begin{figure}[]
\centering
\begin{tikzpicture}[x=.5bp,y=.5bp,line width=.3679bp,line join=round]
  \definecolor{edgeblue}{RGB}{0,0,128}
  \coordinate (T) at (92.5,123.2);
  \coordinate (L) at (5.8,68.4);
  \coordinate (R) at (175.9,68.4);
  \coordinate (B) at (90.9,11.8);

  \def\straightarc#1#2#3#4#5#6{%
    \fill[black] #3 -- #4 -- #5 -- #6 -- cycle;
    \draw[edgeblue] (#1) -- (#2);
    \draw[black] (#1) -- #6;
    \draw[black] #6 -- #3 -- #4 -- #5 -- cycle;
  }
  \straightarc{T}{L}{(57.7,98.6)}{(49.5,96)}{(55.3,102.4)}{(54.3,99.1)}
  \straightarc{T}{R}{(127.4,103)}{(133.1,96.6)}{(124.9,99.3)}{(128.3,99.7)}
  \straightarc{L}{B}{(43.2,46.2)}{(48.9,39.7)}{(40.7,42.5)}{(44.1,42.9)}
  \straightarc{R}{B}{(141.3,42.7)}{(133.2,40)}{(138.9,46.4)}{(137.9,43.2)}

  \draw (B) .. controls (38.31,-9.07) and (14.23,18.35) .. (L);
  \draw (B) .. controls (143.33,-9.13) and (167.65,18.51) .. (R);
  \filldraw (41,6.7) -- (34.1,11.8) -- (42.7,10.8) -- (39.5,9.7) -- cycle;
  \filldraw (139,10.9) -- (147.6,11.8) -- (140.6,6.7) -- (142.2,9.7) -- cycle;
  \foreach \vtx in {T,L,R,B}
    \filldraw[fill=red,draw=black] (\vtx) circle[radius=.75bp];

  \pgfresetboundingbox
  \path[use as bounding box] (-.127,-.406) rectangle (179.509,126.377);
\end{tikzpicture}
\caption{Illustration of a 4-vertex digraph}
\label{ff2}
\end{figure}

Here, we want to remark that Fact \ref{fac99} indicates that an out-degree two vertex together with an $\ell-1$-vertex bidirected path whose two end-vertices lie in the out-neighbors of the out-degree two vertex forms a digraph which contains every orientation of $C_{\ell}$ as a subdigraph, except cyclic $C_{\ell}$.
Figure \ref{ff2} is an illustration of a 4-vertex digraph which contains every orientation of $C_4$ as a spanning subgraph, except cyclic $C_4$.
Note that Fact \ref{fac99} will allow us to dispense with $(*)$ in the almost covering part for any non-cyclic oriented cycle $\overline{C_{\ell}}$.

Following a standard application of the Diregularity lemma, we obtain a partition and then build a reduced digraph where two vertices are connected by a directed edge if the corresponding clusters form a regular pair with the fixed direction of density at least a given positive constant.
In the reduced digraph, we apply a celebrated result of Koml\'{o}s \cite{MR1767021}, and obtain an almost tiling of star\footnote{The orientations of the edges within a star will not affect the embedding process.}.
For each leaf of a star, we use $(*)$ to find a copy of $\overline{C_\ell}$ with one vertex in the center cluster and $\ell-1$ vertices in the leaf cluster.
These $\ell-1$ vertex-disjoint copies of $\overline{C_\ell}$ form the auxiliary graph $\mathcal{Q}$ in Definition \ref{def27}.
For non-cyclic oriented cycles, Fact \ref{fac99} together with Lemma \ref{lem2.7} also gives such an embedding (see Lemma \ref{lem2.9}).

\subsection{Basic notation}
In this subsection, we introduce some notation throughout the paper.
For a digraph $D:= D(V, E)$, we write $|D|=|V(D)|$ and $e(D)=|E(D)|$.
For $U\< V(D)$, $D[U]$ denotes the induced digraph of $D$ on $U$.
For pairwise disjoint vertex subsets $V_1,\dots,V_r$, let $D[V_1,\dots,V_r]:=D[V_1\cup\dots\cup V_r]$.
Let $D-U:=D[V(D)\backslash U]$.
For two subsets $A, B\< V(D)$, we use $E(A, B)$ to denote the set of edges which direct from $A$ to $B$, and $e(A, B):=|E(A, B)|$.
Given $A\subseteq V(D)$, $v\in V(D)$ and each $\ast\in \{+, -\}$, $N^{\ast}_{A}(v):=N^{\ast}(v)\cap A$, and $d^{\ast}_{A}(v):=|N^{\ast}_{A}(v)|$.
When $A=V(D)$, we drop the subscript and simply write $d^{\ast}(v):=|N^{\ast}(v)|$ and $d(v):=d^{+}(v)+d^{-}(v)$.
For $A\subseteq V(D)$, and each $\ast\in \{+, -\}$, $N^{\ast}(A):=\bigcap_{v\in A}N^{\ast}(v)$.
For any integers $a\leq b$, $[a, b]:=\{i\in \mathbb{Z}: a\leq i\leq b\}$ and $[a]:= [1, a]$.

When we write $\beta\ll \gamma$, we always mean that $\beta, \gamma$ are constants in $(0, 1)$, and there exists $\beta_{0}=\beta_{0}(\gamma)$ such that the subsequent statements hold for all $0<\beta\leq \beta_{0}$.
Hierarchies of other lengths are defined analogously.

The rest of the paper is organized as follows.
In Section \ref{sec2}, we will present the aforementioned lemmas, and give the proof of Theorem \ref{thm3}.
In Section \ref{sec3}, we will introduce the digraph regularity lemma and some related lemmas.
Then we give the proof of Almost covering Lemma.
The proof of Absorbing Lemma is in Section \ref{sec4}.
The proofs of Lemmas \ref{lem2.21}, \ref{lem2.20} and \ref{lem:extra} are given in Section \ref{sec5}.
In Section \ref{sec:small}, we consider the case $0<\alpha<1/\ell$.

\section{Proof of Theorem \ref{thm3}}\label{sec2}
In this section, we first introduce the central lemmas that are needed for the proof of Theorem \ref{thm3}.
This section is devoted to explaining how they work together to give the proof of Theorem \ref{thm3}.
The proofs of these lemmas are then presented in full details in Section \ref{sec3} and Section \ref{sec4} respectively.

A crucial and necessary step in our proof is to find a family of vertex-disjoint copies of $\overline{C_{\ell}}$ in $D$, which covers all but a small set of vertices.
The following result guarantees the existence of such a $\overline{C_{\ell}}$-tiling.
The proof of Lemma \ref{lem2.1} will be presented in Section \ref{sec3}.

\begin{lemma}[Almost covering Lemma]\label{lem2.1}
Given $\mu, \delta>0$ and $\ell\geq 3$, there exists $\varepsilon>0$ such that the following holds for sufficiently large $n$.
Let $D$ be an $n$-vertex $\varepsilon n$-bipseudorandom digraph with
$\delta^{0}(D)\geq (\frac{1}{\ell}+\mu)n$.
If $\overline{C_{\ell}}$ is cyclic, suppose further that $D$ satisfies $(*)$.
Then $D$ contains a $\overline{C_{\ell}}$-tiling which covers all but at most $\delta n$ vertices.
\end{lemma}

Lemma \ref{lem2.2} provides an absorbing set in $D$, whose proof can be found in Section \ref{sec4}.
As we shall also apply the Absorbing Lemma in Section \ref{sec:small}, we only assume that $\delta^0(D)\geq\mu n$ in this lemma.

\begin{lemma}[Absorbing Lemma]\label{lem2.2}
Given $\mu, \gamma>0$ and $\ell\geq 3$, there exist $\varepsilon, \xi>0$ such that the following holds for sufficiently large $n$.
Let $D$ be an $n$-vertex $\varepsilon n$-bipseudorandom digraph with
$\delta^{0}(D)\geq \mu n$.
If $\ell=3$ or $\overline{C_{\ell}}$ is cyclic, suppose further that $D$ satisfies $(*)$.
Then $D$ contains a $\xi$-absorbing set $A$ of size at most $\gamma n$.
\end{lemma}

Now we give the proof of Theorem \ref{thm3} using Lemma \ref{lem2.1} and Lemma \ref{lem2.2}.

\begin{proof} [Proof of Theorem \ref{thm3}]
Given $\mu>0$ and $\ell\in\mathbb{N}$ with $\ell\geq 3$, we choose
\begin{center}
$\frac{1}{n}\ll \varepsilon \ll\delta\ll\xi\ll\gamma\ll\mu$.
\end{center}
Let $D$ be an $n$-vertex $\varepsilon n$-bipseudorandom digraph with $\delta^{0}(D)\geq (1/\ell+\mu)n$.
As in Theorem \ref{thm3}, we assume $(*)$ if $\ell=3$ or $\overline{C_{\ell}}$ is cyclic.
Applying Lemma \ref{lem2.2} to $D$, it holds that there exists a $\xi$-absorbing set $A$ of size at most $\gamma n$.
Note that $A$ can be used to absorb every $L\subseteq V(D)\backslash A$ of size at most $\xi n$ with $|A\cup L|\in\ell\mathbb{N}$.
Let $D':=D-A$ and $n':=|D'|$.
Since $n'\geq n/2$, $D'$ is $4\varepsilon n'$-bipseudorandom and, whenever $D$ satisfies $(*)$, so does $D'$ with $4\varepsilon$ in place of $\varepsilon$.
As $\gamma \ll \mu$, it holds that $\delta^{0}(D')\geq (1/\ell+\mu/2)n$.
Applying Lemma \ref{lem2.1} on $D'$ with $\frac{\mu}{2}$ in place of $\mu$ and $4\varepsilon$ sufficiently small, we obtain a $\overline{C_{\ell}}$-tiling $\mathcal{T}$ which covers all but a set $L$ of at most $\delta n$ vertices in $D'$.
Since $|A\cup L|=n-\ell|\mathcal{T}|\in\ell\mathbb{N}$ and $\delta\ll \xi$, the absorbing property of $A$ implies that $D[A\cup L]$ contains a $\overline{C_{\ell}}$-factor, which together with $\mathcal{T}$ forms a $\overline{C_{\ell}}$-factor in $D$.
\end{proof}

\subsection{Almost perfect tiling}\label{sec3}
Normally, to obtain an almost $\overline{C_{\ell}}$-tiling, we shall adopt the Diregularity lemma, and build an auxiliary digraph.
This roughly reduces the problem to finding in the auxiliary digraph some certain structures.
However, in our opinion, the minimum semi-degree can not guarantee some strong conclusion.
Instead, our proof makes use of some weak conclusion in the reduced graph which together with the expansion of bipseudorandom digraph implies the existence of an almost perfect $\overline{C_{\ell}}$-tiling.

To find an almost perfect tiling, an important ingredient in our proof is Szemer\'{e}di's Regularity Lemma.
In this paper, we make use of a degree form of the diregularity lemma \cite{MR1395865}.
We shall first introduce some notation.
Given a graph $G$ and a pair $(V_{1}, V_{2})$ of vertex disjoint subsets of $V(G)$, the \emph{density} of $(V_{1}, V_{2})$ is defined as

\begin{center}
$d(V_{1}, V_{2})=\frac{e(V_{1}, V_{2})}{|V_{1}||V_{2}|}$.
\end{center}

\begin{defn}[]\label{def2.1}
Given $\varepsilon>0$, a graph $G$ and a pair $(V_{1}, V_{2})$ of vertex disjoint subsets of $V(G)$, we say that the pair $(V_1, V_2)$ is $\varepsilon $-\emph{regular} if for all $X\subseteq V_{1}$ and $Y\subseteq V_{2}$ satisfying

\[
|X| \ge \varepsilon |V_{1}| ~\text{and}~ |Y| \ge \varepsilon |V_{2}|,
\]
we have
\[
|d(X,Y) - d(V_1,V_2)|  \le  \varepsilon.
\]
In addition, a pair $(V_{1}, V_{2})$ is $(\varepsilon, \beta)$-\emph{regular} if it is $\varepsilon$-regular and $d(V_1, V_2)\geq \beta$ for some $\beta>0$.
\end{defn}

\begin{lemma}[Slicing Lemma, \cite{MR1395865}]\label{lem2.4}
Assume $(V_{1}, V_{2})$ is $\varepsilon$-regular with density $d$. For some $\alpha\geq \varepsilon$, let $V_{1}'\subseteq V_{1}$ with $|V_{1}'|\geq \alpha|V_{1}|$ and $V_{2}'\subseteq V_{2}$ with $|V_{2}'|\geq \alpha|V_{2}|$. Then $(V_{1}', V_{2}')$ is $\varepsilon'$-regular with $\varepsilon':=\max\{2\varepsilon, \varepsilon/\alpha\}$ and for its density $d'$ we have $|d'-d|\leq\varepsilon$.
\end{lemma}

\begin{lemma}[Degree form of the Diregularity lemma, \cite{Yo26}]\label{lem2.5}
For every $\varepsilon>0$ and all numbers $M', M''$ there are numbers $M$ and $n_0$ such that if
\begin{itemize}
  \item $G$ is a digraph on $n\geq n_0$ vertices;
  \item $\{U_0, \dots, U_{M''}\}$ is a partition of the vertices of $G$, and
  \item $\beta\in[0, 1]$ is any real number, then there is a partition of the vertices of $G$ into $V_0, V_1, \dots, V_k$ and a spanning subdigraph $G'$ of $G$ such that the following hold:
  \item $M'\leq k\leq M$;
  \item $|V_0|\leq \varepsilon n$;
  \item $|V_1|=\dots=|V_k|=:m$;
  \item for every $i\in[k]$, $V_i$ is contained in some $U_j$, $0\leq j\leq M^{\prime\prime}$;
  \item $d^{+}_{G'}(x)>d^{+}_{G}(x)-(\beta+\varepsilon)n$ for all vertices $x\in V(G)$;
  \item $d^{-}_{G'}(x)>d^{-}_{G}(x)-(\beta+\varepsilon)n$ for all vertices $x\in V(G)$;
  \item for all $i=1, \dots, k$ the digraph $G'[V_i]$ is empty;
  \item for all $1\leq i, j\leq k$ with $i\neq j$ the bipartite graph whose vertex classes are $V_i$ and $V_j$ and whose edges are all the $(V_i, V_j)$ edges in $G'$ is $\varepsilon$-regular and has density either 0 or density at least $\beta$.
\end{itemize}
\end{lemma}

The vertex sets $V_1,...,V_k$ are called clusters, $V_0$ is called the exceptional set and the vertices in $V_0$ are called exceptional vertices.
The last condition of the lemma says that all pairs of clusters are $\varepsilon$-regular in both directions (but possibly with different densities).
We call the spanning digraph $G'\subseteq G$ given by the Diregularity lemma the \emph{pure digraph}.
Given clusters $V_1,...,V_k$ and a digraph $G$, the reduced digraph $R$ with parameters $(\varepsilon, d)$ is the digraph
whose vertex set is $[k]$ and in which $ij$ is an edge if and only if the bipartite graph whose vertex
classes are $V_i$ and $V_j$ and whose edges are all the $(V_i, V_j)$ edges in $G$ is $\varepsilon$-regular and has density
at least $d$. 

To prove Lemma \ref{lem2.1}, we also need the following celebrated result by Koml\'{o}s \cite{MR1767021}.

\begin{lemma}[\cite{MR1767021}]\label{lem2.6}
Given $\ell\geq 3$ and $\varepsilon>0$, the following holds for sufficiently large $n$.
If $G$ is an $n$-vertex graph with $\delta(G)\geq \frac{n}{\ell}$, then $G$ contains a $K_{1, \ell-1}$-tiling which covers all but at most $\varepsilon n$ vertices.
\end{lemma}

To build a copy of $\overline{C_{\ell}}$ in the bipseudorandom digraph, we also need the following result of Araujo, Balogh, Krueger, Piga, and Treglown \cite{MR4700637} which states that there exists a bidirected path with some constant length in the bipseudorandom digraph.

\begin{lemma}[\cite{MR4700637}]\label{lem2.7}
Suppose $D$ is a $t$-bipseudorandom digraph and $B_1, \dots, B_{\ell}\subseteq V(D)$ are pairwise disjoint sets with $|B_i|\geq 2t$ for every $i\in [\ell]$. Then there exists a bidirected path $(v_1, \dots, v_{\ell})$ in $D$ with $v_i\in B_i$ for every $i\in [\ell]$.
\end{lemma}

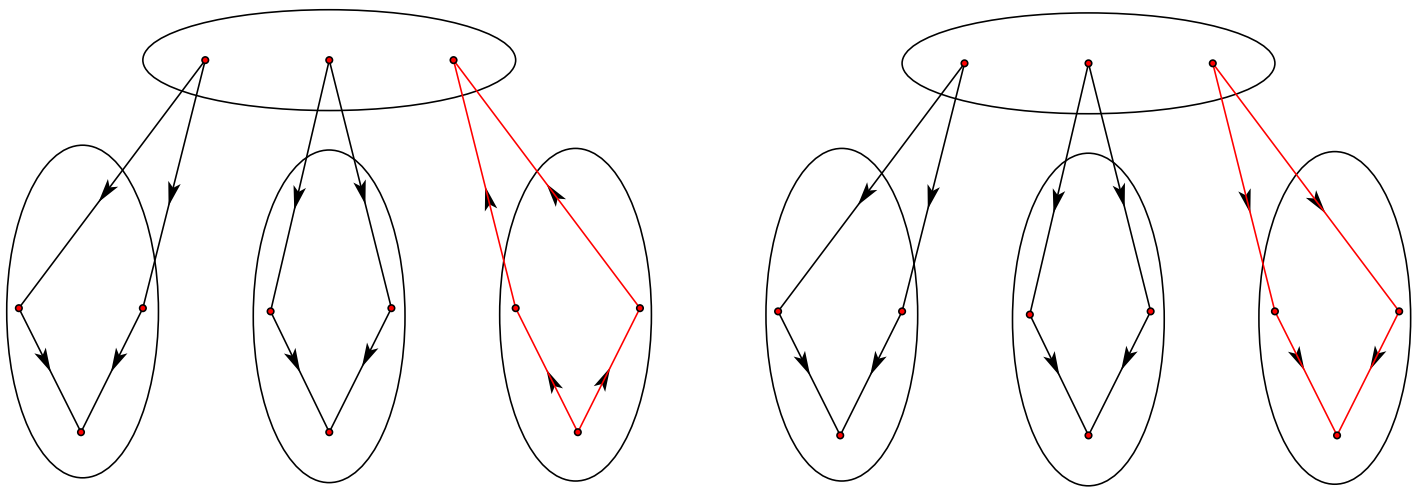
\begin{figure}[]
\centering
\begin{tikzpicture}[x=.5bp,y=.5bp,line width=.30219bp,line join=round]
  \def\Qarc#1#2#3#4{%
    \path (#2) -- (#3) coordinate[pos=#4] (tip);
    \pgfmathanglebetweenpoints{\pgfpointanchor{#2}{center}}{\pgfpointanchor{#3}{center}}%
    \edef\arcangle{\pgfmathresult}%
    \begin{scope}[shift={(tip)},rotate=\arcangle]
      \fill[black] (0,0) -- (-9.1,2.4) -- (-7,0) -- (-9.1,-2.4) -- cycle;
    \end{scope}
    \draw[#1] (#2) -- (#3);
  }
  \foreach \dx/\dy/\panel in {0/0/1,284.7/-1.2/2}{
    \begin{scope}[shift={(\dx,\dy)}]
      \draw (123.4,161.3) ellipse[x radius=34.95bp,y radius=9.45bp];
      \foreach \centre in {(30.9,67.05),(123.35,65.25),(215.75,65.85)}
        \draw \centre ellipse[x radius=14.225bp,y radius=31.175bp];

      \coordinate (T1) at (76.9,161.3);
      \coordinate (L1) at (7,68.3);
      \coordinate (R1) at (53.5,68.3);
      \coordinate (B1) at (30.3,21.8);
      \coordinate (T2) at (123.4,161.3);
      \coordinate (L2) at (101.4,67.1);
      \coordinate (R2) at (146.7,68.3);
      \coordinate (B2) at (123.4,21.8);
      \coordinate (T3) at (170,161.3);
      \coordinate (L3) at (193.3,68.3);
      \coordinate (R3) at (239.9,68.3);
      \coordinate (B3) at (216.6,21.8);

      \Qarc{black}{T1}{L1}{.573} \Qarc{black}{T1}{R1}{.588}
      \Qarc{black}{L1}{B1}{.516} \Qarc{black}{R1}{B1}{.516}
      \Qarc{black}{T2}{L2}{.597} \Qarc{black}{T2}{R2}{.582}
      \Qarc{black}{L2}{B2}{.506} \Qarc{black}{R2}{B2}{.475}
      \ifnum\panel=1\relax
        \Qarc{red}{B3}{L3}{.505} \Qarc{red}{B3}{R3}{.523}
        \Qarc{red}{L3}{T3}{.491} \Qarc{red}{R3}{T3}{.502}
      \else
        \Qarc{red}{T3}{L3}{.605} \Qarc{red}{T3}{R3}{.605}
        \Qarc{red}{L3}{B3}{.477} \Qarc{red}{R3}{B3}{.473}
      \fi
      \foreach \vtx in {T1,L1,R1,B1,T2,L2,R2,B2,T3,L3,R3,B3}
        \filldraw[fill=red,draw=black] (\vtx) circle[radius=.61bp];
    \end{scope}
  }
  \pgfresetboundingbox
  \path[use as bounding box] (-.2109,.163) rectangle (532.177,181.586);
\end{tikzpicture}
\caption{Two different $\mathcal{Q}$ with $\ell=4$}
\label{ff1}
\end{figure}

Lemma \ref{lem2.9} is an embedding tool for our purpose.
To elaborate on this, we first define an auxiliary graph $\mathcal{Q}$ which contains a $\overline{C_{\ell}}$-factor with $\ell\geq 3$ respectively.
Here, we want to remark that by considering orientation, there are many different $\mathcal{Q}$ for every $\ell\geq 3$.
Figure \ref{ff1} is an illustration of two different $\mathcal{Q}$ with $\ell=4$.

\begin{defn}[]\label{def27}
Given $\ell\geq 3$, let $\mathcal{Q}$ be an oriented graph with
\begin{itemize}
  \item $V(\mathcal{Q}):=U_1\cup U_2\cup \dots \cup U_{\ell}$ with pairwise disjoint $U_i$ and $|U_i|=\ell-1$ for each $i\in [\ell]$;
  \item for every $i\in [2, \ell]$, $\mathcal{Q}[\{v_{i-1}\}\cup U_i]$ is a copy of $\overline{C_{\ell}}$, where $U_1=\{v_1,\dots,v_{\ell-1}\}$;
  \item $\mathcal{Q}[U_1]$ is an independent set and there are no other directed edges.
\end{itemize}
\end{defn}

The following lemma is an essential gadget which works for the auxiliary graph $\mathcal{Q}$ in our proof.
By Fact \ref{fac99}, every non-cyclic $\overline{C_{\ell}}$ has a source-vertex and a sink-vertex.
In this case we are able to build such an auxiliary graph by putting one source-vertex (resp. sink-vertex), say $v_i\in U_1$, and a bidirected path in $N^{+}(v_i)\cap U_{i+1}$ (resp. $N^{-}(v_i)\cap U_{i+1}$) for each $i\in [\ell-1]$.
For an arbitrary orientation, we can use one directed edge between the two clusters and complete the copy of $\overline{C_{\ell}}$ by $(*)$.

\begin{lemma}\label{lem2.9}
Given $\varepsilon', \beta>0$ with $\varepsilon'<\frac{\beta}{2}$, $\ell\geq 3$ and $a\in [\ell]$, there exists $\varepsilon>0$ such that the following holds for sufficiently large $n$.
Let $D$ be an $n$-vertex $\varepsilon n$-bipseudorandom digraph with vertex partition $V(D)=V_1\cup V_2\cup \dots \cup V_{\ell}$.
Let $|V_i|=|V_j|$ for distinct $i, j\in[\ell]$, $(V_1, V_i)$ be $(\varepsilon', \beta)$-regular for every $i\in [2, a]$, and $(V_i, V_1)$ be $(\varepsilon', \beta)$-regular for every $i\in [a+1, \ell]$ for some $a\in [1, \ell]$.
If $\overline{C_{\ell}}$ is cyclic, suppose further that $D$ satisfies $(*)$.
Then there exists a copy of some such $\mathcal{Q}$ in $D$ with $U_i\subseteq V_i$ for each $i\in [\ell]$.
\end{lemma}

\begin{proof}
Given $\varepsilon', \beta>0$ with $\varepsilon'<\frac{\beta}{2}$, we shall choose $\frac{1}{n}\ll\varepsilon\ll \varepsilon', \beta$.
Let $m:=|V_i|=|V_j|=\frac{n}{\ell}$ for distinct $i, j\in[\ell]$.

Suppose first that $D$ satisfies $(*)$.
For each $i\in[2,\ell]$, we shall find a copy of $\overline{C_{\ell}}$ with one vertex in $V_1$ and $\ell-1$ vertices in $V_i$.
Let $W$ be the set of vertices in $V_1$ already used. Since $|W|\leq\ell-2$, for every $i\in[2,a]$, it holds that
\begin{center}
$e_D(V_1\backslash W,V_i)\geq\beta m^2-(\ell-2)m\geq\varepsilon n^2$.
\end{center}
For every $i\in[a+1,\ell]$, the same inequality holds for $e_D(V_i,V_1\backslash W)$.
In the first case, we apply $(*)$ with the sets $V_i,\dots,V_i,V_1\backslash W$ in this order, and in the second case we take $V_1\backslash W,V_i,\dots,V_i$.
In both cases, the resulting bidirected path together with the directed edge from its last vertex to its first vertex gives the desired copy of $\overline{C_{\ell}}$.
These $\ell-1$ vertex-disjoint copies of $\overline{C_{\ell}}$ form a copy of $\mathcal{Q}$.

Next, we show that for a non-cyclic oriented cycle $\overline{C_{\ell}}$, we can obtain a copy of $\mathcal Q$ without using $(*)$.
Since either $(V_1, V_i)$ or $(V_i, V_1)$ is $(\varepsilon', \beta)$-regular for every $i\in [2, \ell]$, it holds that for each $i\in [2,a]$ all but at most $\varepsilon'm$ vertices in $V_1$ have at least $(\beta-\varepsilon')m\geq\frac{\beta}{2}m$ out-neighbors in $V_i$, and for each $i\in [a+1,\ell]$ the corresponding assertion holds for in-neighbors.
Thus we are able to greedily pick $\ell-1$ vertices in $V_1$, say $\{u_1, \dots, u_{\ell-1}\}$, so that $|N^{+}(u_i)\cap V_{i+1}|\geq (\beta-\varepsilon')m\geq \frac{\beta}{2}m$ for every $i\in [a-1]$ and $|N^{-}(u_i)\cap V_{i+1}|\geq (\beta-\varepsilon')m\geq \frac{\beta}{2}m$ for every $i\in [a, \ell-1]$.

As $\frac{1}{n}\ll\varepsilon\ll\varepsilon', \beta$ and $m=\frac{n}{\ell}$, it holds that $\frac{\beta}{2}m\geq 2(\ell-1)\lceil\varepsilon n\rceil$.
For each $i\in[\ell-1]$, we choose $\ell-1$ pairwise disjoint subsets of size $2\lceil\varepsilon n\rceil$ in the corresponding neighborhood.
By Lemma \ref{lem2.7}, it holds that for every $i\in [\ell-1]$ and some $\ast\in \{+, -\}$, $D[N^{\ast}(u_i)\cap V_{i+1}]$ contains a bidirected path \footnote{Every non-cyclic cycle $\overline{C_{\ell}}$ contains a vertex whose out-degree is two.
Hence, under the framework of the Diregularity lemma, Lemma \ref{lem2.6} together with Lemma \ref{lem2.7} guarantees a $\overline{C_{\ell}}$-tiling which covers all but at most $\delta n$ vertices for any given $\delta>0$ in the randomly perturbed digraph.} on $\ell-1$ vertices which together with $u_i$ forms a digraph which contains a copy of $\overline{C_{\ell}}$ as a subdigraph, and these $\ell-1$ vertex-disjoint copies of $\overline{C_{\ell}}$ form a copy of $\mathcal{Q}$.
\end{proof}

Equipped with the aforementioned embedding lemma, we are ready to prove Lemma \ref{lem2.1}.
We sketch the proof idea of Lemma \ref{lem2.1}.
First, we adopt the Diregularity lemma on $D$, and obtain a corresponding reduced digraph.
Then, in the reduced digraph, we shall find an almost perfect star-tiling $\mathcal{T}$.
For every element in $\mathcal{T}$, say $\mathcal{K}$, we apply Lemma \ref{lem2.9} on the clusters of $\mathcal{K}$ to obtain a tiling of $\mathcal{Q}$ which covers almost all vertices in every clusters of $\mathcal{K}$.

In the following, we give the proof of Lemma \ref{lem2.1}.
\begin{proof}[Proof of Lemma \ref{lem2.1}]
Given $\mu, \delta>0$, we shall choose $\frac{1}{n}\ll \varepsilon\ll 1/M\ll 1/M'\ll\varepsilon'\ll\eta\ll \beta\ll \zeta\ll \mu, \delta$.
Here $M'$ is sufficiently large for Lemma \ref{lem2.6} with $\zeta$ in place of $\varepsilon$, $M$ is given by Lemma \ref{lem2.5}, and we choose $\varepsilon$ after $M$ is given.
Applying Lemma \ref{lem2.5} with $\varepsilon'>0$ and $\beta>0$ and the trivial initial partition, we obtain an $\varepsilon'$-regular partition $\mathcal{P}:=\{V_0, \dots, V_k\}$, where $M'\leq k\leq M$ and $|V_1|=\dots=|V_k|=m$.
Let $R$ be the reduced digraph of the pure digraph with parameters $(\varepsilon',\beta)$.
Since $m\delta^0(R)\geq\delta^0(D)-(\beta+\varepsilon')n-|V_0|$ and $mk\leq n$, it holds that $\delta^{0}(R)\geq (\frac{1}{\ell}+\frac{\mu}{2})k$.

Applying Lemma \ref{lem2.6} to the underlying graph of $R$ with $\delta^{0}(R)\geq (\frac{1}{\ell}+\frac{\mu}{2})k$, it holds that there exists a $K_{1, \ell-1}$-tiling, say $\mathcal{T}$, in $R$ which covers all but at most $\zeta k$ vertices.
Let $\mathcal{T}:=\{\mathcal{K}_{1},\dots, \mathcal{K}_{t}\}$ be the family of the vertex-disjoint copies of $K_{1, \ell-1}$ in $\mathcal{T}$ for some $t\in \mathbb{N}$.
For every copy of $K_{1, \ell-1}$ in $\mathcal{T}$, say $\mathcal{K}_{1}$, we assume $V(\mathcal{K}_{1})=\{V_{1}, V_{2}, \dots, V_{\ell}\}$, where $V_1$ is the center and we order the leaves as in Lemma \ref{lem2.9}.
Now, we construct a tiling $\mathcal{Q}_{\mathcal{K}_1}$ in $D[V_{1}, V_{2}, \dots, V_{\ell}]$ by greedily picking vertex-disjoint copies of $\mathcal{Q}$ in $D[V_{1}, V_{2}, \dots, V_{\ell}]$ with $U_i\subseteq V_i$ for each $i\in[\ell]$ until $\mathcal{Q}_{\mathcal{K}_1}$ is maximal.
We claim that $\mathcal{Q}_{\mathcal{K}_1}$ covers all but at most $\eta m$ vertices in $V_i$ for each $i\in [\ell]$.
Otherwise, let $V'_i$ be the set of uncovered vertices in $V_i$ for each $i\in[\ell]$.
As each copy of $\mathcal{Q}$ contains $\ell-1$ vertices in each $V_i$, we have $|V'_1|=\dots=|V'_{\ell}|\geq\eta m$.
Since either $(V_{1}, V_{i})$ or $(V_{i}, V_{1})$ is $(\varepsilon', \beta)$-regular for every $i\in [2,\ell]$ in the pure digraph, Lemma \ref{lem2.4} implies that for each $i\in[2, \ell]$, either $(V'_1, V'_i)$ or $(V'_i, V'_1)$ is $(\varepsilon'', \frac{\beta}{2})$-regular for some $\varepsilon'':=\max\{2\varepsilon', \frac{\varepsilon'}{\eta}\}=\frac{\varepsilon'}{\eta}$.
Let $n'=\ell|V'_1|\geq \ell\eta n/(2M)$. By the remark following Theorem \ref{thm3}, we may use $\varepsilon(n/n')^2\leq\varepsilon(2M/(\ell\eta))^2$ in $D[V'_1,\dots,V'_\ell]$.
Here the regular pairs in the pure digraph give the same lower bounds on the numbers of directed edges and on the degrees of the chosen vertices in $D$ as in the proof of Lemma \ref{lem2.9}.
Since $\varepsilon$ is chosen sufficiently small after $M$ is given, by the proof of Lemma \ref{lem2.9} we are able to obtain another copy of $\mathcal{Q}$ in $D[V'_1, \dots, V'_{\ell}]$, a contradiction.

Since $|V_0|\leq \varepsilon' n$, and $\mathcal{T}$ in $R$ covers all but at most $\zeta k$ vertices, we obtain a $\mathcal{Q}$-tiling in $D$ which covers all but at most
\begin{center}
$|V_0|+\zeta mk+\eta mk\leq \delta n$,
\end{center}
since $\frac{1}{n}\ll\varepsilon\ll\varepsilon'\ll \eta\ll \zeta\ll\delta$.
\end{proof}

\subsection{Absorbing}\label{sec4}
In this subsection, we give a proof of Lemma \ref{lem2.2}.
In the proof, we need the following result which follows from the proof of a result (\cite{MR4080942}, Lemma 2.2) by Nenadov and Pehova.

\begin{lemma}[\cite{MR4080942}]\label{lem2.11}
Let $H$ be an oriented graph with $h\geq 2$ vertices, $\gamma>0$ and $t\in \mathbb{N}$ be constants. Then there exists $\xi:=\xi(h, t, \gamma)>0$ such that the following holds for sufficiently large $n$. Suppose that $D$ is a digraph with $n$ vertices such that every $S\in \binom{V(D)}{h}$ has a family of at least $\gamma n$ vertex-disjoint $(H, t)$-absorbers. Then $D$ contains a $\xi$-absorbing set of size at most $\gamma n$.
\end{lemma}

Here, we note that the crux in the original proof of Lemma 2.2 in \cite{MR4080942} lies in (i) the bipartite template which was obtained by Montgomery \cite{rm2014} and (ii) a random vertex set of size $\Omega(n)$ which contains sufficiently many copies of $H$ with one prescribed vertex.
The first part is still available in the process of constructing an absorbing set in our setting.
For (ii), given $v\in V(D)$ and $W\subseteq V(D)\backslash\{v\}$ with $|W|<\gamma n$, choose an $h$-set $S$ containing $v$ and disjoint from $W$, and an $(H,t)$-absorber $A_S$ for $S$ disjoint from $W$.
The $H$-factor in $D[A_S\cup S]$ gives a copy of $H$ containing $v$ and avoiding $W$.
Repeating this argument, we obtain $\Omega(n)$ copies of $H$ containing $v$ which are vertex-disjoint apart from $v$.
Thus a random vertex set obtained by choosing each vertex independently with a fixed positive probability contains the other $h-1$ vertices of linearly many such copies for every $v$ a.a.s.
Applying the Chernoff Bound and the union bound, the second part is also available in our setting.
Hence, Lemma \ref{lem2.11} follows from the proof of Lemma 2.2 in \cite{MR4080942}.

So the key point in the process of applying Lemma \ref{lem2.11} is to build linearly many vertex-disjoint absorbers for every $S\in \binom{V(D)}{\ell}$.
In the following, we shall employ the latticed-based absorbing method \cite{HMWY20211} and we first need the notion of $H$-reachability from \cite{HMWY20211} which originates in \cite{MR3338027}.

\begin{defn}
  Let $D, H$ be given as aforementioned and $m, t\in \mathbb{N}$. Then we say that two vertices $u, v\in V(D)$ are \emph{$(H, m, t)$-reachable} (in $D$) if for any vertex set $W$ of at most $m$ vertices, there is a set $S\subseteq V(D)\backslash (W\cup\{u,v\})$ of size at most $ht-1$ such that both $D[S\cup \{u\}]$ and $D[S\cup \{v\}]$ have $H$-factors, where we call such $S$ an \emph{$H$-connector} for $u, v$. Moreover, a set $U\subseteq V(D)$ is \emph{$(H, m, t)$-closed} if every two vertices $u, v\in U$ are $(H, m, t)$-reachable, where the corresponding $H$-connector for $u, v$ may not be contained in $U$. If two vertices $u, v\in V(D)$ are $(H, m, 1)$-reachable, then we say $u$ is \emph{1-reachable} to $v$.
\end{defn}

The following result (Lemma \ref{lem2.14}) builds a sufficient condition to ensure that every subset $S\subseteq V(D)$ with $|S|=\ell$ has linearly many vertex-disjoint absorbers.
We use the argument of Han, Morris, Wang, and Yang (\cite{HMWY20211}, Lemma 3.10) with the following adjustment to the size of an absorber in our definition.


\begin{lemma}[\cite{HMWY20211}]\label{lem2.14}
Given $\beta>0$, $t, h\in \mathbb{N}$ with $h\geq 3$ and an $h$-vertex digraph $H$, the following holds for sufficiently large $n\in \mathbb{N}$. Let $D$ be an $n$-vertex digraph such that $V(D)$ is $(H, \beta n, t)$-closed. Then every $S\in \tbinom{V(D)}{h}$ has a family of at least $\frac{\beta}{h^{3}t}n$ vertex-disjoint $(H, ht)$-absorbers.
\end{lemma}

\begin{proof}
Let $S=\{x_1,\dots,x_h\}$. By the definition of closedness, we can find a copy of $H$ containing any given vertex and avoiding any set of at most $\beta n$ other vertices, by taking a connector and using the factor containing the given vertex.
Choose a copy of $H$ with vertex set $\{y_1,\dots,y_h\}$ disjoint from $S$.
For each $i\in[h]$, choose an $H$-connector $S_i$ for $x_i,y_i$ of size at most $ht-1$, avoiding $S$, the chosen copy and all the previously chosen connectors.
Let $A_S=\bigcup_{i\in[h]}(S_i\cup\{y_i\})$.
Then both $D[A_S]$ and $D[A_S\cup S]$ contain an $H$-factor, and $|A_S|\leq h^2t$.
As $h$ divides $|A_S|$, we can add vertex-disjoint copies of $H$ to make $|A_S|=h^2t$.
Repeating the above process and avoiding the previous absorbers, we obtain the desired family, since at each step we need to avoid at most $\frac{\beta n}{h}+O(h^2t)<\beta n$ vertices.
\end{proof}

Based on Lemma \ref{lem2.14}, it suffices to show that $V(D)$ is closed.

\begin{lemma}\label{lem2.15}
Given $\mu>0$ and $\ell\in \mathbb{N}$ with $\ell\geq 3$, there exist positive constants $\varepsilon, \beta$ and $t\in \mathbb{N}$ such that the following holds for sufficiently large $n$.
Let $D$ be an $n$-vertex $\varepsilon n$-bipseudorandom digraph with $\delta^{0}(D)\geq \mu n$.
If $\ell=3$ or $\overline{C_{\ell}}$ is cyclic, suppose further that $D$ satisfies $(*)$.
Then $V(D)$ is $(\overline{C_{\ell}}, \beta n, t)$-closed.
\end{lemma}

Now, we give the proof of Lemma \ref{lem2.2} by using Lemma \ref{lem2.11}, Lemma \ref{lem2.14}, and Lemma \ref{lem2.15}.

\begin{proof}[Proof of Lemma \ref{lem2.2}]
Given $\ell\geq 3$ and constants $\gamma, \mu$.
Then we shall choose $\frac{1}{n}\ll\varepsilon\ll\xi\ll\gamma\ll\beta, \frac{1}{t}\ll \mu$.
Here we may decrease $\gamma$ so that $\gamma\leq\beta/(\ell^3t)$, and choose $\varepsilon$ sufficiently small after $\xi$ is given.
Applying Lemma \ref{lem2.15} with $\ell\geq 3$ and $\mu>0$, it holds that $V(D)$ is $(\overline{C_{\ell}}, \beta n, t)$-closed for every $\ell\geq 3$.
Applying Lemma \ref{lem2.14} with $h=\ell$, it holds that every $S\in\binom{V(D)}{\ell}$ has $\frac{\beta}{\ell^3 t}n$ vertex-disjoint $(\overline{C_{\ell}}, \ell t)$-absorbers.
Lemma \ref{lem2.11} with $\ell t$ in place of $t$ implies that for every $\ell\geq 3$, it holds that $D$ contains an $\xi$-absorbing set of size at most $\gamma n$.
\end{proof}

Now it remains to prove Lemma \ref{lem2.15} whose proof will be given in next the subsection.

\subsection{Proof of Lemma \ref{lem2.15}}
In the following, we shall use the latticed-based absorbing method developed by Han \cite{MR3632565} and begin with the following notion introduced by Keevash and Mycroft \cite{MR3290271}.
Let $G$ be an $n$-vertex graph. We will often work with a vertex partition $\mathcal{P}=\{V_{1}, \dots, V_{r}\}$ of $V(G)$ for some integer $r\geq 1$. For any subset $S\subseteq V(G)$, the \emph{index vector} of $S$ with respect to $\mathcal{P}$, denoted by $i_{\mathcal{P}}(S)$, is the vector in $\mathbb{Z}^{r}$ whose $i$th coordinate is the size of the intersections of $S$ with $V_{i}$ for each $i\in [r]$. For each $j\in [r]$, let $\textbf{u}_{j}\in \mathbb{Z}^{r}$ be the $j$th unit vector, i.e. $\textbf{u}_{j}$ has 1 on the $j$th coordinate and 0 on the other coordinates. A \emph{transferral} is a vector of the form $\textbf{u}_{i}-\textbf{u}_{j}$ for some distinct $i, j\in [r]$. A vector $\textbf{v}\in \mathbb{Z}^{r}$ is an \emph{$s$-vector} if all its coordinates are non-negative and their sum is $s$. Given $\mu>0$ and an $h$-vertex graph $H$, we say that an $h$-vector \textbf{v} is \emph{$(H, \mu)$-robust} if for any set $W$ of at most $\mu n$ vertices, there is a copy of $H$ in $G-W$ whose vertex set has an index vector equal to $\textbf{v}$. Let $I^{\mu}(\mathcal{P})$ be the set of all $(H, \mu)$-robust $h$-vectors and $L^{\mu}(\mathcal{P})$ be the lattice (i.e. the additive subgroup) generated by $I^{\mu}(\mathcal{P})$.

Here is a brief proof outline for Lemma~\ref{lem2.15}.
In order to prove that $V(D)$ is closed, we adopt a less direct approach and build on the merging techniques developed in \cite{HMWY20211}.
We first find a vertex subset $U$ such that in $D[U]$ every vertex is 1-reachable to $\Omega(n)$ vertices (see Lemma \ref{lem2.21}).
For a non-cyclic oriented cycle we may take $U=V(D)$.
We partition $U$ into a constant number of parts each of which is closed (see Lemma~\ref{lem2.18}).
Then we try to merge some of them into a larger (still closed) part by analyzing the graph structures.
Lemma~\ref{lem2.19} allows us to iteratively merge two distinct parts into a closed one, given the existence of a transferral. Therefore, the key step is to find a transferral (see Lemma~\ref{lem2.20}), where we shall use $(*)$ or the Diregularity lemma together with some embedding arguments. 
Finally, we use the closedness of $U$ to show that $V(D)$ is closed.
The following lemma can be used to construct a partition such that each part is closed.

Here, we remark that the proofs of Lemma 4.1 and Lemma 4.4 in \cite{HMWY20211} give Lemma \ref{lem2.18} and Lemma \ref{lem2.19} respectively, since they only use the vertex sets of the copies of $H$.
For Lemma \ref{lem2.18}, we take $\delta=\gamma_1$ in Lemma 4.1 of \cite{HMWY20211}.

\begin{lemma}[\cite{HMWY20211}]\label{lem2.18}
For any positive constants $\gamma_{1}\leq\beta_{1}$, $h\in \mathbb{N}$ with $h\geq 3$ and an $h$-vertex digraph $H$, there exist $\beta_{2}=\beta_{2}(\gamma_{1}, \beta_{1}, h)>0$ and $t_{2}\in \mathbb{N}$ such that the following holds for sufficiently large $n$.
Let $D$ be an $n$-vertex digraph such that every vertex in $V(D)$ is $(H, \beta_{1} n, 1)$-reachable to at least $\gamma_{1} n$ other vertices.
Then there is a partition $\mathcal{P}=\{V_{1}, \dots, V_{p}\}$ of $V(D)$ with $p\leq \lceil\frac{1}{\gamma_{1}}\rceil$ such that for each $i\in [p]$, $V_{i}$ is $(H, \beta_{2} n, t_{2})$-closed and $|V_{i}|\geq \frac{\gamma_{1}}{2}n$.
\end{lemma}

The following lemma can be used to merge two chosen closed vertex subsets.
\begin{lemma}[\cite{HMWY20211}]\label{lem2.19}
Given any positive integers $h, t\in \mathbb{N}$ with $h\geq 3$, an $h$-vertex digraph $H$ and constant $\beta>0$, the following holds for sufficiently large $n$. Let $D$ be an $n$-vertex digraph with a partition $\mathcal{P}=\{V_{1}, \dots, V_{p}\}$ of $V(D)$ such that each $V_{i}$ is $(H, \beta n, t)$-closed.
For distinct $i, j\in [p]$, if there exist two $h$-vectors $\textbf{s}, \textbf{t}\in I^{\beta}(\mathcal{P})$ such that $\textbf{s} - \textbf{t}=\textbf{u}_{i} - \textbf{u}_{j}$, then $V_{i}\cup V_{j}$ is $\left(H, \frac{\beta n}{2}, 2ht\right)$-closed.
\end{lemma}

Note that to invoke Lemma \ref{lem2.19}, we need the following result which provides a sufficient condition for the existence of a transferral.
We include the proof of Lemma \ref{lem2.20} in Section \ref{sec5}.

\begin{lemma}[]\label{lem2.20}
Given $p, \ell\in \mathbb{N}$ with $\ell\geq 3$, and constants $\mu, \delta_{1}>0$, there exist $\varepsilon, \beta'>0$ such that the following holds for sufficiently large $n$.
Let $D$ be an $n$-vertex $\varepsilon n$-bipseudorandom digraph with $\delta^{0}(D)\geq \mu n$,  $\mathcal{P}=\{V_{1}, \dots, V_{p}\}$ be a partition of $V(D)$ with $|V_{i}|\geq \delta_{1} n$ for each $i\in [p]$. If $\ell=3$ or $\overline{C_{\ell}}$ is cyclic, suppose further that $D$ satisfies $(*)$. If $p\geq 2$, then there exist two $\ell$-vectors $\textbf{s}, \textbf{t}\in I^{\beta'}(\mathcal{P})$ such that $\textbf{s} - \textbf{t}=\textbf{u}_{i} - \textbf{u}_{j}$ for some distinct $i, j\in [p]$.
\end{lemma}

Here, we need another result to guarantee that every vertex in a large vertex subset is 1-reachable to $\Omega(n)$ vertices. Its proof will be given in Section \ref{sec5}.

\begin{lemma}\label{lem2.21}
Given $0<\mu<1$, $\beta=\frac{\mu^4}{8}$ and $\ell\in\mathbb{N}$ with $\ell\geq 3$, there exist $\varepsilon,\gamma>0$ such that the following holds for sufficiently large $n$.
Let $D$ be an $n$-vertex $\varepsilon n$-bipseudorandom digraph with $\delta^{0}(D)\geq \mu n$.
Then there exists $U\subseteq V(D)$ with $|U|\geq(1-\beta)n$ such that every $v\in U$ is $(\overline{C_\ell},\beta n,1)$-reachable in $D[U]$ to at least $\gamma n$ other vertices in $U$.
Moreover, if $\overline{C_\ell}$ is non-cyclic, we can take $U=V(D)$ and replace $\beta$ by $\frac{\mu^2}{8}$ in the reachability condition.
\end{lemma}

Equipped with the upper lemmas, we are ready to prove Lemma \ref{lem2.15}.

\begin{proof}[Proof of Lemma \ref{lem2.15}]
Given $0<\mu<1$ and $\ell\in\mathbb{N}$ with $\ell\geq 3$, we shall choose $\frac{1}{n}\ll \varepsilon\ll \gamma\ll \mu,1/\ell$.
Let $D$ be an $n$-vertex $\varepsilon n$-bipseudorandom digraph with $\delta^{0}(D)\geq \mu n$.
If $\ell=3$ or $\overline{C_{\ell}}$ is cyclic, suppose further that $D$ satisfies $(*)$.
Applying Lemma \ref{lem2.21}, we obtain a vertex subset $U$ of size $n'\geq(1-\mu^4/8)n$ such that every vertex in $U$ is $(\overline{C_\ell},\gamma n',1)$-reachable in $D[U]$ to at least $\gamma n'$ other vertices, where we choose $\gamma\leq\mu^4/8$.
As $|V(D)\backslash U|\leq\mu^4n/8$, it holds that $\delta^0(D[U])\geq\mu n'/2$ and we may use $4\varepsilon$ in $D[U]$ by the remark following Theorem \ref{thm3}.
Applying Lemma \ref{lem2.18} with $\gamma_1=\beta_1=\gamma$, it holds that $U$ admits a partition $\mathcal{P}_0=\{V_1, \dots, V_{p}\}$ with $p\leq \lceil\frac{1}{\gamma}\rceil$.
Meanwhile, each $V_i$ is $(\overline{C_\ell}, \beta_2 n', t_2)$-closed in $D[U]$ with $|V_i|\geq \frac{\gamma_1}{2}n'$.
In the following, we try to merge all possible vertex subsets.

Put $p_0=\lceil 1/\gamma\rceil$ and choose $\beta'>0$ and $4\varepsilon>0$ sufficiently small for Lemma \ref{lem2.20} applied to $D[U]$ with $\mu/2$ in place of $\mu$, $\delta_1=\gamma_1/2$ and every number of parts between $2$ and $p_0$.
Let $\beta_0=\min\{\beta_2,\beta'\}$.
Let $\mathcal{P}':=\{U_1, \dots, U_{p'}\}$ be a partition obtained from $\mathcal P_0$ by $q=p-p'$ successive mergings, with minimum $|\mathcal{P}'|$, such that $|U_i|\geq \frac{\gamma_1}{2}n'$ and $U_i$ is $(\overline{C_\ell},2^{-q}\beta_0 n',(2\ell)^qt_2)$-closed for every $i\in[p']$.
We claim that $p'=1$.
If $p'\geq 2$, then by Lemma \ref{lem2.19} and Lemma \ref{lem2.20}, there exist two vertex parts, say $U_i$ and $U_j$ for distinct $i, j\in [p']$ such that $U_i\cup U_j$ is $(\overline{C_\ell}, 2^{-q-1}\beta_0 n',(2\ell)^{q+1}t_2)$-closed, since $\beta'\geq 2^{-q}\beta_0$.
By taking $U_{i}\cup U_{j}$ as a new part in partition and renaming all the parts if necessary, we get a partition $\mathcal{P}''$ with $|\mathcal{P}''|<|\mathcal{P}'|$, which contradicts the minimality of $|\mathcal{P}'|$. Hence, $U$ is $(\overline{C_\ell},\beta'' n',t')$-closed in $D[U]$ with $\beta''=2^{-p_0}\beta_0$ and $t'=(2\ell)^{p_0}t_2$.

It remains to show that $V(D)$ is closed.
If $U=V(D)$, we are done. Suppose that $U\neq V(D)$.
Let $\beta=\min\{\beta''/4,\mu/8\}$ and $t=\ell t'$.
Given any two distinct vertices $u,v\in V(D)$ and $W\subseteq V(D)$ with $|W|\leq\beta n$, we find two vertex-disjoint copies of $\overline{C_{\ell}}$ with vertex sets $\{u,x_1,\dots,x_{\ell-1}\}$ and $\{v,y_1,\dots,y_{\ell-1}\}$, where all $x_i,y_i$ belong to $U\backslash(W\cup\{u,v\})$.
Indeed, for each of $u,v$ we put the given vertex in position $\ell$ and apply Lemma \ref{lem2.7} to find a bidirected path on $\ell-1$ vertices in $U$.
We choose the first vertex in the out-neighborhood of the given vertex and the last vertex in its in- or out-neighborhood according to the direction of the edge between $\ell-1$ and $\ell$.
This is possible since each of the required neighborhoods still has at least $\mu n/2$ available vertices in $U$.

For each $i\in[\ell-1]$, choose an $\overline{C_{\ell}}$-connector $S_i$ for $x_i,y_i$ in $D[U]$ avoiding $W$, the two copies and all previously chosen connectors, with $|S_i|\leq\ell t'-1$.
At each step at most $\beta n+O(\ell^2t')\leq\beta'' n'$ vertices are forbidden in $U$.
Let $S=\bigcup_{i\in[\ell-1]}(S_i\cup\{x_i,y_i\})$.
Then $|S|\leq(\ell-1)(\ell t'+1)\leq\ell t-1$.
In $D[S\cup\{u\}]$, we use the copy containing $u$ and the factors in $D[S_i\cup\{y_i\}]$ for $i\in[\ell-1]$.
Similarly, in $D[S\cup\{v\}]$, we use the copy containing $v$ and the factors in $D[S_i\cup\{x_i\}]$.
Hence, $V(D)$ is $(\overline{C_\ell},\beta n,t)$-closed.
\end{proof}

\begin{section}{Related Lemmas}\label{sec5}
We first give the proof of Lemma \ref{lem2.21}.

\begin{proof}[Proof of Lemma \ref{lem2.21}]
Given $0<\mu<1$ and $\ell\in\mathbb N$ with $\ell\geq3$, let $\beta=\mu^4/8$ and choose $\frac{1}{n}\ll\varepsilon\ll\gamma\ll\beta,1/\ell$.
Let $D$ be an $n$-vertex $\varepsilon n$-bipseudorandom digraph with $\delta^{0}(D)\geq \mu n$.
For every $v\in V(D)$, let $P_v=N^-(v)\times N^+(v)$.
Let $G$ be the graph with vertex set $V(D)$ where two distinct vertices $u,v$ are adjacent if $|P_u\cap P_v|\geq4\beta n^2$.
For every $uv\in E(G)$, it holds that
\begin{center}
$|N^-(u)\cap N^-(v)|\geq4\beta n$ \quad and \quad $|N^+(u)\cap N^+(v)|\geq4\beta n$.
\end{center}

For any $X\subseteq V(D)$, let $s=|X|$.
Since $|P_v|\geq\mu^2n^2$, by the Cauchy--Schwarz inequality, it holds that
\[
 8\beta s^2n^2\leq\frac{1}{n^2}\left(\sum_{v\in X}|P_v|\right)^2
 \leq\sum_{u,v\in X}|P_u\cap P_v|
 \leq (s+2e(G[X])+4\beta s^2)n^2.
\]
The last inequality follows by considering $u=v$, $uv\in E(G)$ and $uv\notin E(G)$ with $u\neq v$, respectively.
Thus $4\beta s^2\leq s+2e(G[X])$.

Let $U=V(D)$. As long as there exists a vertex $v\in U$ with $d_{G[U]}(v)<\gamma n$, we delete $v$ from $U$.
Let $X$ be the set of deleted vertices and $s=|X|$.
By the choice of these vertices, every vertex in $X$ has at most $\gamma n$ neighbors in $G$ among the vertices deleted after it.
Hence $e(G[X])\leq\gamma ns$, which implies that $s\leq(1+2\gamma n)/(4\beta)\leq\beta n$, as $\gamma\ll\beta$.
Thus $|U|\geq(1-\beta)n$ and $\delta(G[U])\geq\gamma n$.

Let $uv\in E(G[U])$ and let $W$ be any subset of $U$ with $|W|\leq\beta n$.
For each $\ast\in\{+,-\}$, we have
\begin{center}
$|(N^\ast_U(u)\cap N^\ast_U(v))\backslash W|\geq2\beta n$.
\end{center}
Recall that the edge between $\ell$ and $1$ in $\overline{C_\ell}$ is directed from $\ell$ to $1$.
Choose the first vertex of a bidirected path in the common out-neighborhood of $u,v$.
If the edge between $\ell-1$ and $\ell$ is directed towards $\ell$, we put the last vertex in the common in-neighborhood of $u,v$, and otherwise we put it in their common out-neighborhood.
More precisely, we first choose disjoint subsets of size $2\lceil\varepsilon n\rceil$ for these two end-vertices, and then choose such subsets for the other $\ell-3$ vertices, all in $U\backslash(W\cup\{u,v\})$ and pairwise disjoint.
By Lemma \ref{lem2.7}, we obtain a bidirected path on $\ell-1$ vertices which together with either $u$ or $v$ in position $\ell$ contains a copy of $\overline{C_\ell}$.
The vertex set of this path is the desired $\overline{C_\ell}$-connector.

Finally, we show that for a non-cyclic oriented cycle we can take $U=V(D)$.
For this part, let $\beta=\mu^2/8$.
Given $v\in V(D)$, it holds that $|N^{+}(v)|\geq \delta^{0}(D)\geq \mu n$.
Let $\tau_\beta(v)$ denote the set of vertices $u$ such that $|N^{-}(u)\cap N^{+}(v)|\geq 2\beta n$.
Then by double counting $e_D(N^{+}(v), V(D))$, it holds that
\begin{center}
$|N^{+}(v)|\delta^{0}(D)\leq e_D(N^{+}(v), V(D))\leq|\tau_\beta(v)||N^{+}(v)|+2\beta n^2$.
\end{center}
Thus, $|\tau_\beta(v)|\geq \mu n-2\beta n/\mu\geq \frac{\mu}{2}n$.
Now, it suffices to prove $v$ is $(\overline{C_\ell}, \beta n, 1)$-reachable to at least $\gamma n$ vertices.
Let $W$ be an arbitrary vertex subset in $D$ with $|W|\leq \beta n$.
For every $u\in \tau_\beta(v)\backslash\{v\}$, it holds that
\begin{center}
$|N^{-}(u)\cap N^{+}(v)|-|W|\geq \beta n\geq 2(\ell-1)\lceil\varepsilon n\rceil$,
\end{center}
as $\varepsilon\ll\beta,1/\ell$.
Dividing this set into $\ell-1$ disjoint sets of size at least $2\lceil\varepsilon n\rceil$ and applying Lemma \ref{lem2.7}, it holds that there exists a bidirected path on $\ell-1$ vertices in $D[(N^{-}(u)\cap N^{+}(v))\backslash W]$ which together with either $u$ or $v$ forms a digraph containing a copy of $\overline{C_{\ell}}$ as a subdigraph.
Indeed, by Fact \ref{fac99} we may use $u$ as a sink-vertex and $v$ as a source-vertex, respectively.
\end{proof}

Next, we give a proof of Lemma \ref{lem2.20}.
We first use $(*)$ to obtain a transferral for any orientation of $C_{\ell}$.
For non-cyclic oriented cycles with $\ell\geq4$, we also give a proof without using $(*)$.
In this case, we use the Diregularity lemma (Lemma \ref{lem2.5}) and an embedding result (Lemma \ref{lem2.7}).
In particular, such an embedding result allows us to construct vertex-disjoint copies of $\overline{C_{\ell}}$ with different index vectors, which can be used to show the existence of a transferral.
In the latter case, this roughly reduces the problem to finding in the reduced digraph an embeddable structure, which will be made precise later.

\begin{proof}[Proof of Lemma \ref{lem2.20}]
Given $p, \ell\in \mathbb{N}$, and $\mu, \delta_1>0$, we shall choose
\begin{center}
$\frac{1}{n}\ll\varepsilon\ll\beta'\ll 1/M\ll 1/M'\ll\varepsilon'\ll \mu, \delta_1, 1/p, 1/\ell$.
\end{center}
We may assume that $p\geq 2$. Here $M$ is given by Lemma \ref{lem2.5} and $\beta'$ is chosen after $M$ is given.
Let $\beta=\frac{\mu}{10}$, and $\mathcal{P}:=\{V_1, \dots, V_p\}$ be a vertex partition of $V(D)$ with $|V_i|\geq \delta_1 n$ for each $i\in [p]$.

Suppose first that $D$ satisfies $(*)$.
As $e(D)\geq\mu n^2$, there exist $r,s\in[p]$, possibly equal, such that $e_D(V_r,V_s)\geq\mu n^2/p^2$.
For any $W\subseteq V(D)$ with $|W|\leq\beta'n$, let $V'_j=V_j\backslash W$ for each $j\in[p]$.
As $\varepsilon\ll\beta'\ll\mu,\delta_1,1/p$, it holds that $|V'_j|\geq\delta_1n/2$ and
\begin{center}
$e_D(V'_r,V'_s)\geq\mu n^2/p^2-2\beta'n^2\geq\varepsilon n^2$.
\end{center}
For each $i\in[2]$, we apply $(*)$ with
\begin{center}
$U_\ell=V'_r,\quad U_1=V'_s,\quad U_2=V'_i,\quad U_j=V'_1$ for $3\leq j\leq\ell-1$.
\end{center}
When $\ell=3$, the last range is empty.
This gives a copy of $\overline{C_{\ell}}$ in $D-W$ with index vector
\begin{center}
$\textbf{u}_r+\textbf{u}_s+\textbf{u}_i+(\ell-3)\textbf{u}_1$.
\end{center}
As $r,s$ were chosen before $W$, these two $\ell$-vectors, say $\textbf{s},\textbf{t}$ for $i=1,2$ respectively, belong to $I^{\beta'}(\mathcal{P})$.
Obviously, $\textbf{s}-\textbf{t}=\textbf{u}_1-\textbf{u}_2$.

In the following, we assume that $\overline{C_{\ell}}$ is non-cyclic and $\ell\geq4$, and we do not use $(*)$.
Anchoring at the current vertex partition of $V(D)$, we apply Lemma \ref{lem2.5} with $\varepsilon', \beta>0$, and refine the current partition.
After refinement, we denote the $(\varepsilon', \beta)$-regular partition by $\mathcal{P}'=\{V_0, V_{1,1}, \dots, V_{1, s_1}, \dots, V_{p,1}, \dots, V_{p, s_{p}}\}$ where $V_{i, j}\subseteq V_i$ and $s_i\in \mathbb{N}$ for each $i\in [p]$ and $j\in [s_i]$.
Let $R:=R_{\varepsilon', \beta}$ be the reduced digraph of the pure digraph with $|V(R)|=k$, and $\mathcal{V}_{i}:=\{V_{i, 1}, \dots, V_{i, s_{i}}\}$ be a vertex subset of $V(R)$ for each $i\in[p]$.
Let $m$ be the size of each cluster. Since $m\geq n/(2M)$ and $\varepsilon'\ll\delta_1$, each $\mathcal{V}_i$ is nonempty and $\beta'n\leq\beta m/4$.

In this case, we shall find two $\ell$-vectors $\textbf{s}, \textbf{t}\in I^{\beta'}(\mathcal{P})$ such that $\textbf{s} - \textbf{t}=\textbf{u}_{i} - \textbf{u}_{j}$ for some distinct integers $i$ and $j$.
As in the proof of Lemma \ref{lem2.1}, $\delta^{0}(R)\geq \frac{\mu}{2}k\geq 2$. Thus, it holds that $R$ contains a directed path on three vertices, say $V_{i_1, j_1}V_{i_2, j_2}V_{i_3, j_3}$.
Let $W$ be any set of at most $\beta'n$ vertices. For each cluster $V_{i,j}$, let $V'_{i,j}=V_{i,j}\backslash W$.
In the following, we divide the proof into the following five subcases: (i) $i_1=i_2=i_3$; (ii) $i_1=i_2\neq i_3$; (iii) $i_1\neq i_2=i_3$; (iv) $i_1=i_3\neq i_2$; (v) $i_1,i_2,i_3$ are pairwise distinct.

As $V_{i_1, j_1}V_{i_2, j_2}V_{i_3, j_3}$ is a directed path in $R$, it holds that $(V'_{i_1, j_1}, V'_{i_2, j_2})$ and $(V'_{i_2, j_2}, V'_{i_3, j_3})$ are $(\varepsilon'', \frac{\beta}{2})$-regular in the pure digraph with $\varepsilon'':=\max\{2\varepsilon', \frac{\varepsilon'm}{m-\beta'n}\}=2\varepsilon'$.
In the original two regular pairs, all but at most $2\varepsilon^{\prime}m$ vertices of the middle cluster have the two required degrees at least $(\beta-\varepsilon^{\prime})m$. Hence, in $V'_{i_2, j_2}$, there exists a vertex, say $v_1$, with $|N^{-}(v_1)\cap V'_{i_1, j_1}|\geq \frac{\beta}{2}m-\beta'n\geq 2\ell\varepsilon n$ and $|N^{+}(v_1)\cap V'_{i_3, j_3}|\geq \frac{\beta}{2}m-\beta'n\geq 2\ell\varepsilon n$, as $\frac{1}{n}\ll \varepsilon\ll \beta'\ll\mu$ and $\beta=\frac{\mu}{10}$.
In each application of Lemma \ref{lem2.7} below, we first choose disjoint subsets of size $2\lceil\varepsilon n\rceil$ for the successive vertices of the path.
We put both end-vertices of the path in the required neighborhood of a sink-vertex or a source-vertex and use Fact \ref{fac99}. Since $\ell\geq 4$, the path on $\ell-1$ vertices has at least one internal vertex.

First, without loss of generality, let $i_1=i_2=i_3=1$.
In $\mathcal{V}_2$, we arbitrarily choose a cluster, say $V_{2, 1}$.
We have $V'_{2,1}=V_{2,1}\backslash W$.
Note that $|V'_{2, 1}|\geq m-\beta'n\geq 2\ell\varepsilon n$.
As $|N^{-}(v_1)\cap V'_{1, j_1}|\geq 2\ell\varepsilon n$ and $|N^{+}(v_1)\cap V'_{1, j_3}|\geq 2\ell\varepsilon n$, it holds that by Lemma \ref{lem2.7}, there exists a bidirected path on $\ell-1$ vertices which has one internal vertex in $V'_{2, 1}$ and $\ell-2$ vertices in $N^{-}(v_1)\cap V'_{1, j_1}$, and together with $v_1$ forms a digraph which contains a copy of $\overline{C_{\ell}}$ as subdigraph.
This copy of $\overline{C_{\ell}}$ gives us an $\ell$-vector $\textbf{t}\in I^{\beta'}(\mathcal{P})$.
Similarly, there exists a bidirected path on $\ell-1$ vertices with all its vertices in $N^{-}(v_1)\cap V'_{1, j_1}$ which together with $v_1$ forms a digraph which contains a copy of $\overline{C_{\ell}}$ as subdigraph.
This copy of $\overline{C_{\ell}}$ gives us an $\ell$-vector $\textbf{s}\in I^{\beta'}(\mathcal{P})$.
Obviously, $\textbf{s} - \textbf{t}=\textbf{u}_{1} - \textbf{u}_{2}$.

Second, without loss of generality, let $i_1=i_2=1$, and $i_3=2$.
As $|N^{-}(v_1)\cap V'_{1, j_1}|\geq 2\ell\varepsilon n$ and $|N^{+}(v_1)\cap V'_{2, j_3}|\geq 2\ell\varepsilon n$, it holds that by Lemma \ref{lem2.7}, there exists a bidirected path on $\ell-1$ vertices in $N^{-}(v_1)\cap V'_{1, j_1}$ which together with $v_1$ forms a digraph which contains a copy of $\overline{C_{\ell}}$ as subdigraph.
This copy of $\overline{C_{\ell}}$ gives us an $\ell$-vector $\textbf{s}\in I^{\beta'}(\mathcal{P})$.
Similarly, by Lemma \ref{lem2.7}, there exists a bidirected path on $\ell-1$ vertices with one internal vertex in $V'_{2, j_3}$, and $\ell-2$ vertices in $N^{-}(v_1)\cap V'_{1, j_1}$ which together with $v_1$ forms a digraph which contains a copy of $\overline{C_{\ell}}$ as subdigraph.
This copy of $\overline{C_{\ell}}$ gives us an $\ell$-vector $\textbf{t}\in I^{\beta'}(\mathcal{P})$.
Obviously, $\textbf{s} - \textbf{t}=\textbf{u}_{1} - \textbf{u}_{2}$.
Note that the calculation of the case $i_1\neq i_2=i_3$ is the same, using $v_1$ as a source-vertex and interchanging the roles of the first and the third clusters.

Next, we shall consider the case $i_1=i_3\neq i_2$.
Without loss of generality, let $i_1=i_3=1$, and $i_2=2$.
By the similar arguments as above, there exists a vertex in $V'_{1, j_1}$, say $v_2$, so that $|N^{+}(v_2)\cap V'_{2, j_2}|\geq 2\ell\varepsilon n$.
It holds that by Lemma \ref{lem2.7}, there exists a bidirected path on $\ell-1$ vertices in $N^{+}(v_2)\cap V'_{2, j_2}$ which together with $v_2$ forms a digraph which contains a copy of $\overline{C_{\ell}}$ as subdigraph.
This copy of $\overline{C_{\ell}}$ gives us an $\ell$-vector $\textbf{t}\in I^{\beta'}(\mathcal{P})$.
Similarly, by Lemma \ref{lem2.7}, there exists a bidirected path, say $P$, on $\ell-1$ vertices with one internal vertex in $V'_{1,j_3}$ and $\ell-2$ vertices in $N^{+}(v_2)\cap V'_{2,j_2}$.
Let $\{x,y\}$ be the two ending-vertices of $P$.
Then $v_2x,v_2y\in E(D)$, and $P$ together with $v_2$ forms a digraph which contains a copy of $\overline{C_{\ell}}$ as a subdigraph.
This copy of $\overline{C_{\ell}}$ gives us an $\ell$-vector $\textbf{s}\in I^{\beta'}(\mathcal{P})$.
Obviously, $\textbf{s} - \textbf{t}=\textbf{u}_{1} - \textbf{u}_{2}$.

The rest of the proof was devoted to deal with the last case. Without loss of generality, we may assume $i_1=1$, $i_2=2$, and $i_3=3$.
As $|N^{-}(v_1)\cap V'_{1, j_1}|\geq 2\ell\varepsilon n$ and $|N^{+}(v_1)\cap V'_{3, j_3}|\geq 2\ell\varepsilon n$, it holds that by Lemma \ref{lem2.7}, there exists a bidirected path on $\ell-1$ vertices in $N^{-}(v_1)\cap V'_{1, j_1}$ which together with $v_1$ forms a digraph which contains a copy of $\overline{C_{\ell}}$ as subdigraph.
This copy of $\overline{C_{\ell}}$ gives us an $\ell$-vector $\textbf{s}\in I^{\beta'}(\mathcal{P})$.
Similarly, by Lemma \ref{lem2.7}, there exists a bidirected path on $\ell-1$ vertices with one internal vertex in $N^{+}(v_1)\cap V'_{3, j_3}$, and $\ell-2$ vertices in $N^{-}(v_1)\cap V'_{1, j_1}$ which together with $v_1$ forms a digraph which contains a copy of $\overline{C_{\ell}}$ as subdigraph.
This copy of $\overline{C_{\ell}}$ gives us an $\ell$-vector $\textbf{t}\in I^{\beta'}(\mathcal{P})$.
Obviously, $\textbf{s} - \textbf{t}=\textbf{u}_{1} - \textbf{u}_{3}$.
We are done.
\end{proof}

Finally, we give the following result used in the proof of Theorem \ref{thm11}.

\begin{lemma}\label{lem:extra}
Given $\varepsilon>0$ and $\ell\geq 3$, there exists $c>0$ such that the following holds for sufficiently large $n$.
Let $D_0$ be an $n$-vertex digraph. Then $D_0\cup D^{*}(n,c/n)$ a.a.s. satisfies $(*)$.
\end{lemma}

\begin{proof}
Given $\varepsilon>0$ and $\ell\geq 3$, we may assume that $\varepsilon<1/2$.
Let $\eta=\varepsilon/(8\ell^2)$ and choose $\varepsilon'\ll\eta$.
We first consider $D_0\cup D_1\cup D_2$, where $D_1=D^*(n,c_1/n)$ and $D_2=D^*(n,c_2/n)$ are independent and $c_1,c_2$ are sufficiently large constants.

Let $V_1,\dots,V_\ell$ be pairwise disjoint vertex subsets of size at least $\eta n$ with $e_{D_0}(V_\ell,V_1)\geq\eta n^2$.
By Lemma \ref{lem1}, $D_1$ is a.a.s. $\varepsilon'n$-bipseudorandom.
Fix any such $D_1$.
By double counting, there are at least $\eta n/2$ vertices $v_1\in V_1$ with $|N^-_{D_0}(v_1)\cap V_\ell|\geq\eta n/2$.
Starting from these vertices and applying Lemma \ref{lem2.7} repeatedly, we obtain $\lfloor\eta n/4\rfloor$ vertex-disjoint bidirected paths $(v_1,\dots,v_{\ell-1})$ in $D_1$ with $v_i\in V_i$ for each $i\in[\ell-1]$.
Indeed, each of the above sets still has at least $2\lceil\varepsilon'n\rceil$ available vertices before the last application.

For each of these paths, we consider the pairs $\{v_{\ell-1},v_\ell\}$ with $v_\ell\in N^-_{D_0}(v_1)\cap V_\ell$.
All these pairs are distinct and there are at least $\eta^2 n^2/10$ of them.
As $D_2$ is independent of $D_1$, the probability that none of them forms a bidirected edge in $D_2$ is at most
\begin{center}
$(1-c_2/n)^{\eta^2 n^2/10}\leq \exp(-c_2\eta^2n/10)$.
\end{center}
Since there are at most $(\ell+1)^n$ choices of $V_1,\dots,V_\ell$, by the union bound, a.a.s. we can find the desired bidirected path with $v_\ell v_1\in E(D_0)$ for every such choice.

Choose $c\geq c_1+c_2$. We may take $D_1\cup D_2\subseteq D^*(n,c/n)$, as $1-(1-c_1/n)(1-c_2/n)\leq c/n$.
Moreover, a.a.s. $D^*(n,c/n)$ has at most $\varepsilon n^2/2$ directed edges.
Hence, given $U_1,\dots,U_\ell$ as in $(*)$ for $D=D_0\cup D^*(n,c/n)$, it holds that $e_{D_0}(U_\ell,U_1)\geq\varepsilon n^2/2$.
To deal with the possible intersections, assign to each vertex a number in $[\ell]$ uniformly and independently, and let $V_i$ be the set of vertices in $U_i$ assigned $i$.
The expected number of directed edges from $V_\ell$ to $V_1$ in $D_0$ is at least $\varepsilon n^2/(2\ell^2)$.
By the Chernoff Bound, the probability that some $|V_i|<\eta n$ is $o(1)$.
As this event contributes at most $o(n^2)$ to the above expectation, we can choose pairwise disjoint $V_i\subseteq U_i$ as required.
This completes the proof.
\end{proof}
\end{section}

\section{The case \texorpdfstring{$0<\alpha<1/\ell$}{0 < alpha < 1/ell}}\label{sec:small}

In Section \ref{sec1}, we have shown that when $0<\alpha<1/\ell$, we need to add more random directed edges to $D_0$ in general.
Here we give the corresponding upper bound.

\begin{cor}\label{cor:small}
Given $0<\alpha<1/\ell$ and $\ell\geq 3$, there exists $c>0$ such that the following holds for sufficiently large $n\in\ell\mathbb{N}$.
Let $D_0$ be an $n$-vertex digraph with $\delta^0(D_0)\geq\alpha n$.
Then $D_0\cup D(n,p)$ a.a.s. contains a $\overline{C_\ell}$-factor if $p\geq cn^{-(\ell-1)/\ell}$.
\end{cor}

\begin{proof}
By Lemma \ref{mon} and monotonicity, it suffices to consider $D=D_0\cup D^*(n,p)$ with $p=cn^{-(\ell-1)/\ell}$.
Applying Lemma \ref{lem2.2} with $\alpha$ in place of $\mu$ and $\gamma=1/4$ to $D_0$ together with a random subdigraph $D^*(n,c'/n)$ of $D^*(n,p)$, where $c'$ is a sufficiently large constant, we a.a.s. obtain a $\xi$-absorbing set $A$ of size at most $n/4$. Since the absorbing property is preserved when we add directed edges, $A$ is also a $\xi$-absorbing set in $D$.
Here we use Lemmas \ref{lem1} and \ref{lem:extra} for $c'$ and take $0<\xi<1/2$.

Let $G(n,p)$ be the underlying graph of $D^*(n,p)$.
We claim that a.a.s. every vertex set of size at least $\xi n$ contains a copy of $C_\ell$ in $G(n,p)$.
Indeed, given a vertex set $U$ of size $m=\lceil\xi n\rceil$, let $X$ be the number of copies of $C_\ell$ in $G(n,p)[U]$.
Then
\[
 \mathbb{E}X=\frac{m(m-1)\cdots(m-\ell+1)}{2\ell}p^\ell
 \geq \frac{(\xi/2)^\ell c^\ell}{2\ell}n.
\]
If two distinct copies of $C_\ell$ have $i\geq 1$ common edges, then they have at least $i+1$ common vertices.
Thus, the sum of the joint probabilities over all ordered pairs of distinct copies sharing an edge is at most
\[
 O\left(\sum_{i=1}^{\ell-1}n^{2\ell-i-1}p^{2\ell-i}\right)
 =O\left(\sum_{i=1}^{\ell-1}n^{1-i/\ell}\right)=o(n).
\]
By Janson's inequality \cite{MR3524748}, $\mathbb{P}(X=0)\leq\exp(-\mathbb{E}X+o(n))$.
Choosing $c$ sufficiently large such that $\mathbb{E}X\geq 2n$, the claim follows from the union bound over at most $2^n$ choices of $U$.

Since each copy of $C_\ell$ in $G(n,p)$ gives a copy of $\overline{C_{\ell}}$ in $D^*(n,p)$, by greedily picking vertex-disjoint copies of $\overline{C_{\ell}}$ in $D-A$, we obtain a $\overline{C_\ell}$-tiling which covers all but a set $L$ of at most $\xi n$ vertices.
As $|A\cup L|\in\ell\mathbb{N}$, $D[A\cup L]$ contains a $\overline{C_\ell}$-factor. This completes the proof.
\end{proof}

\begin{section}{Acknowledgements}
The authors thank the referees for their careful reading of the manuscript and their helpful comments. In particular, they thank one of the referees for suggesting how to improve the lower bound construction.
The present version was prepared in response to the referees' comments on the original manuscript submitted on 3~November 2025.

\medskip
\noindent\textbf{Declaration of AI use.}
The authors used ChatGPT 6.3 (OpenAI) only during revision. It helped them develop and check the additional proofs prompted by the referees’ comments and incorporate these proofs into the original manuscript. They also used AI to convert the two PDF figures in the original manuscript into TikZ code.
\end{section}

\end{document}